%% file: main_Delort.tex
\documentclass{amsart}

\usepackage{amsmath}
\usepackage{mathtools}
\usepackage{amsthm,amssymb,color,comment}
\usepackage{bbm}
\usepackage{hyperref}
\usepackage[TS1,T1]{fontenc}
\usepackage{inputenc}
\usepackage{dsfont}
\usepackage{tikz}
\usepackage{enumitem}
\usepackage[noadjust]{cite}
\usepackage{graphicx}
\usepackage{float}
\usetikzlibrary{decorations.pathreplacing}

\numberwithin{equation}{section}
\numberwithin{subsection}{section}

\theoremstyle{plain}
\newtheorem{thm}{Theorem}[section]

\newtheorem{lem}[thm]{Lemma}
\newtheorem{prop}[thm]{Proposition}

\theoremstyle{definition}

\theoremstyle{remark}
\newtheorem{rem}[thm]{Remark}

\newcommand{\norm}[1]{\left\Vert#1\right\Vert}
\newcommand{\abs}[1]{\left\vert#1\right\vert}
\newcommand{\set}[1]{\left\{#1\right\}}
\newcommand{\R}{\mathbb R}

\newcommand{\N}{\mathbb N}

\newcommand{\Z}{\mathbb Z}
\newcommand{\eps}{\varepsilon}

\newcommand{\diverg}{\operatorname{div}}

\newcommand{\supp}{\operatorname{supp}}

\newcommand{\dd}{ \; \mathrm{d}}
\newcommand{\T}{\mathbb T}
\newcommand{\curl}{\operatorname{curl}}
\newcommand{\Le}{\mathbb P}

\newenvironment{proofsection}
  {\par\pushQED{\qed}\normalfont\ignorespaces}
  {\popQED\par\ignorespacesafterend}
\title{Existence of vortex sheets without distinguished sign}

\author{Josef Demmel}
\address{Department of Mathematics, Friedrich-Alexander-Universit\"at Erlangen-N\"urnberg, Cauerstr.~11, 91058 Erlangen, Germany}
\email{josef.demmel@fau.de}
\author{Emil Wiedemann}
\address{Department of Mathematics, Friedrich-Alexander-Universit\"at Erlangen-N\"urnberg, Cauerstr.~11, 91058 Erlangen, Germany}
\email{emil.wiedemann@fau.de}

\keywords{two-dimensional Euler equations, vorticity, vortex sheet, Delort solutions, weak solutions, existence, convex integration}
\subjclass[2020]{35Q31 (primary), 35A01, 35A02, 35D30, 76B03, 76B47 (secondary)}

\begin{document}

\begin{abstract}
    We consider vortex sheet solutions for the $2D$ incompressible Euler equations on $\R^2$: The vorticity should be a finite Radon measure in $H^{-1}$. Delort in 1991 proved global existence of solutions in this class under the assumption that the initial vorticity have a distinguished sign, using a compactness/concentration-cancellation approach. We show, by completely different methods, existence and non-uniqueness without the distinguished sign assumption. We adapt the convex integration scheme of Bru\`e--Colombo--Kumar and construct appropriate subsolutions for any vortex sheet data. 
\end{abstract}

\maketitle

\section{Introduction}

Consider the incompressible Euler equations
\begin{align}\label{eq:E}\tag{E}
    \begin{cases}
        \partial_t u + \diverg (u \otimes u) + \nabla p = 0 \\
        \diverg u =0
    \end{cases}
\end{align}
on the plane $\R^2$. The two-dimensional case allows for a reformulation in terms of the \emph{vorticity} $\omega:=\curl u$, which is formally transported along the flow:
\begin{align}\label{vorttrans}
    \partial_t\omega+u\cdot\nabla\omega=0,
\end{align}
where the velocity can be recovered from the vorticity by means of the \emph{Biot--Savart law}
\begin{align*}
    u(x)=(K*\omega)(x):=\frac{1}{2\pi}\int_{\R^2}\frac{(x-y)^\perp}{|x-y|^2}\omega(y) \dd y,
\end{align*}
where we set $
    v^\perp:=\begin{pmatrix}
-v_2 \\
v_1
\end{pmatrix}$ for a vector $v\in\R^2$. 

An initial condition for the Euler equations~\eqref{eq:E} can therefore be posed by specifying an initial vorticity. One expects from~\eqref{vorttrans} that rearrangement-invariant norms, such as $L^p$, should be preserved by the Euler evolution.

Yudovich~\cite{Yudovich1963} showed existence and uniqueness within the class of solutions whose vorticities are in $(L^1\cap L^\infty)(\R^2)$ uniformly in time, see Lemma~\ref{lem:Yudov} below. DiPerna and Majda~\cite{DiPMLp} showed existence for vorticity in $L^1\cap L^p$, for any $p>1$, and the case $p=1$ was covered in~\cite{VW}. Only much more recently, several results on the non-uniqueness in this class have been produced~\cite{VishikI, VishikII, VishikBook, VishikSpain, BCK26E, HouQinSongZhang2026, Choi2026, Coiculescu2026I, Coiculescu2026II, Sorella}, so that it is now fair to say that existence and non-uniqueness hold in the $L^1\cap L^p$ class for any $1\leq p<\infty$. (The older result~\cite{MR2838398} gave non-unique weak solutions with arbitrary initial data on the torus, particularly such with vorticity in $L^p$, however these solutions will not remain in that vorticity class for any positive time.)

There are, however, physically relevant Euler evolutions whose vorticity is slightly more singular than $L^1$. We deal here with \emph{vortex sheets}, the simplest example of which is a stationary shear flow. For a general introduction to vortex sheets, see~\cite[Chapters 9 and 11]{MR1867882}. Mathematically, we mean by \emph{vortex sheet} a measure $\omega\in (\mathcal{M}\cap H^{-1})(\R^2)$, where $\mathcal M$ is the space of signed Radon measures with finite total variation, and $H^{-1}$ the dual of the Sobolev space $H^1$. (Note that $H^1(\R^2)=H^1_0(\R^2)$.) 

In his celebrated work~\cite{Delort}, building on previous investigations of DiPerna and Majda~\cite{DiPMLp, MR924702}, Delort proved existence of weak solutions with vorticity $\omega\in (\mathcal{M}\cap H^{-1})(\R^2)$ under the assumption that the vorticity initially has distinguished sign, i.e., $\omega_0\geq0$ or $\omega_0\leq 0$ (Delort's solutions propagate the sign in time). Simpler variants or alternative proofs have later been provided in~\cite{MR1254126, MR1220787, Schochet}.

The signed case has remained open so far (the solutions constructed in~\cite{MR4544797} instantaneously leave the class of vortex sheets). See however~\cite{MR1842346} for a special case. Here, we prove the following:

%Let us note that, if $\omega\in H^{-1}(\R^2)$, then $u\in L^2_{loc}(\R^2)$, and $u$ will be globally in $L^2$ only if the total circulation $\int_{\R^2}\omega(x)\dd x=0$.

%Please define at first occurrence: Leray projection $\Le$.\\

\begin{thm}\label{thm:main}
Let $\omega_0\in\mathcal{M}(\R^2)\cap H^{-1}(\R^2)$ and set $u_0=K*\omega_0$. Then there exist infinitely many distinct weak solutions $u$ of \eqref{eq:E} with initial data $u_0$ and vorticity $\omega:=\operatorname{curl}u$ such that
\begin{align*}
    u-u_0\in C([0,\infty);L^2(\R^2)),\quad
\omega\in C_{w^*}([0,\infty);\mathcal{M}(\R^2))
          \cap C((0,\infty);L^1(\R^2)).
\end{align*}
Moreover, if $\omega_0\in L^1(\R^2)$, then $\omega\in C([0,\infty);L^1(\R^2))$.
\end{thm}

As usual, we say that $u\in L^2_{loc}(\R^2\times(0,\infty);\R^2)$ is a weak solution of~\eqref{eq:E} if it solves the equations in the sense of distributions: For all $\phi\in C_c^2(\R^2\times(0,\infty);\R^2)$ such that $\diverg\phi=0$, 
\begin{align*}
    \int_0^\infty\int_{\R^2}(\partial_t\phi\cdot u+\nabla\phi:u\otimes u)\dd x\dd t=0,
\end{align*}
and for every $\psi\in C_c^1(\R^2)$ and almost every $t>0$, we have $\int_{\R^2}\nabla\psi\cdot u(t)\dd x=0$.

\begin{rem}
    Within the solution class of Theorem~\ref{thm:main}, the velocity satisfies $u(t)=K*\omega(t)$, and the total circulation is conserved $\omega(t)(\R^2)=\omega_0(\R^2)$ by Lemma \ref{lem:FourProp}, applied to $u(t)-u_0$. In particular, in the setting of Theorem~\ref{thm:main}, one does not in general get finite-energy solutions, nor would one expect them.
\end{rem}

\begin{rem}
    Our solutions do not generally preserve positivity (or negativity) of the vorticity, as we perturb with a dipole that concentrates positive and negative values at the same time. In other words: When we choose $\omega_0\geq 0$, Theorem~\ref{thm:main} will not give us $\omega(t)\geq0$ for positive times. 
\end{rem}

In the rest of this introduction, we shall recall the classical compactness argument for the distinguished-sign case and point out where it breaks down in the general signed situation; then we give an outline of our convex integration construction, where the actual convex integration scheme is an adaptation of the work of Bru\`e--Colombo--Kumar \cite{BCK26E} to the full space $\R^2$, though we can make substantial simplifications as we do not aim for integrability higher than $L^1$. A key novelty however is the construction of the subsolution, demonstrated in Section~\ref{sec:subsltn}.

\subsection{The classical concentration-cancellation approach}
Let us briefly summarise the classical existence proof for $\omega_0\in(\mathcal M^+\cap H^{-1})(\R^2)$. We follow Schochet~\cite{Schochet}. The method has been called \emph{concentration-cancellation} as it allows to identify a limit of approximate solutions as a weak solution of Euler even when strong convergence fails due to concentrations in the approximating velocity sequence. This is related to \emph{compensated compactness}, where oscillations (and not concentrations) cancel. 

For a sufficiently integrable solution of Euler, the weak formulation of the vorticity equation~\eqref{vorttrans} reads
\begin{align}\label{eq:weakvort}    \int_0^T\int_{\R^2}\partial_t\phi\omega\dd x\dd t+\int_0^T\int_{\R^2}\nabla\phi\cdot u\omega\dd x\dd t=0
\end{align}
for every test function $\phi\in C_c^1(\R^2\times(0,\infty))$.

Using the Biot--Savart law, one may rewrite the second integral. Moreover, exploiting the symmetry in the resulting integral between the dummy variables $x$ and $y$, equality~\eqref{eq:weakvort} turns into
\begin{align}\label{eq:schochetvort}    \int_0^T\int_{\R^2}\partial_t\phi\omega\dd x\dd t+\int_0^T\int_{\R^2}\int_{R^2}H_\phi(x,y,t)\omega(x,t)\omega(y,t)\dd x\dd y\dd t=0
\end{align}
with
\begin{align*}
    H_\phi(x,y,t)=\frac{1}{4\pi}\frac{(x-y)^\perp}{|x-y|^2}\cdot(\nabla\phi(x,t)-\nabla\phi(y,t)).
\end{align*}
It is easy to see that $H_\phi$ is bounded on all of $\R^2\times \R^2\times(0,\infty)$ and continuous except across the diagonal $\{x=y\}$, and therefore~\eqref{eq:schochetvort} is well-defined for any measure $\omega$ which doesn't charge the diagonal; in particular, thanks to the assumption $\omega\in H^{-1}$, this is the case for vortex sheets. Note, in contrast, that the distributional formulation of the vorticity transport equation~\eqref{eq:weakvort} does not make sense in the vortex sheet class, as the product $u\omega$ need not be locally integrable; this is precisely the advantage of passing to~\eqref{eq:schochetvort} instead.

One can then show that, in the vortex sheet class, the symmetrised vorticity formulation~\eqref{eq:schochetvort} is in fact equivalent to the standard weak formulation of~\eqref{eq:E} in terms of the velocity.

Now, take a sequence of approximate solutions $\omega^\varepsilon$, obtained, say, from a mollification of the initial datum at scale $\varepsilon>0$ (indeed, the $2D$ Euler equations enjoy global well-posedness for smooth initial datum). We want to let $\varepsilon\to0$ and show that the limit is still a solution of Euler.

Thanks to the above, it suffices to determine the limit of 
\begin{align*}    \int_0^T\int_{\R^2}\int_{R^2}H_\phi(x,y,t)\omega^\varepsilon(x,t)\omega^\varepsilon(y,t)\dd x\dd y\dd t.
\end{align*}
As the only problematic region is the diagonal $\{x=y\}$, we localise around it using some $\delta>0$ and a nonnegative function $\eta_\delta\in C_c^\infty(\R)$ that is constantly $1$ on the ball $B_\delta(0)$ and whose support shrinks to zero as $\delta\to0$. It is then enough to show that (for a suitable choice of $\eta_\delta$)
\begin{align*}    \lim_{\delta\to0}\sup_{\varepsilon>0}\left|\int_0^T\int_{\R^2}\int_{R^2}H_\phi(x,y,t)\eta_\delta\left({|x-y|}\right)\omega^\varepsilon(x,t)\omega^\varepsilon(y,t)\dd x\dd y\dd t\right|=0.
\end{align*}
Now the expression within the $\delta\to0$ limit is bounded by a constant times 
\begin{align}\label{eq:vortmax}
    \sup_t\sup_\varepsilon\sup_{x\in\R^2}|\omega^\varepsilon|(B_\delta(x))
\end{align}
due to the uniform (in $t$ and $\varepsilon$) bound on the total variation of $\omega^\varepsilon$. 

When $\omega\geq0$ and correspondingly $\omega^\varepsilon\geq0$ for all $\varepsilon$, then for all $t$, $x$, and $\epsilon$,
\begin{align*}
    |\omega^\varepsilon|(B_\delta(x))&=\omega^\varepsilon(B_\delta(x))\leq \int_{\R^2}\eta_\delta\left({|x-y|}\right)\omega^\varepsilon(y)\dd y\\
    &=-\int_{\R^2}\nabla^\perp\eta_\delta\left({|x-y|}\right)\cdot u^\varepsilon(y)\dd y\\
    &\leq \norm{u^\epsilon}_{L^2(x+\supp\eta_\delta)}\norm{\nabla\eta_\delta}_{L^2}.
\end{align*}
It can be shown (no matter whether $\omega$ changes sign or not) that $\norm{u^\epsilon}_{L^2(x+\supp\eta_\delta)}$ is bounded uniformly in $\varepsilon$ and $x$ (this requires the $H^{-1}$ bound on the vorticities), and that $\eta_\delta$ can be chosen in such a way that $\norm{\nabla\eta_\delta}_{L^2}\to0$ as $\delta\to0$, concluding the proof.

So the only place where the sign condition on $\omega$ enters is in the seemingly innocuous estimate $|\omega^\varepsilon|(B_\delta(x))=\omega^\varepsilon(B_\delta(x))\leq \int_{\R^2}\eta_\delta\left({|x-y|}\right)\omega^\varepsilon(y)\dd y$. However this is not a mere technicality that could be easily overcome, but it is fundamentally related to the fact that the $H^{-1}$ norm prevents concentration for a \emph{nonnegative} (or nonpositive) family of measures, but not for a family of measures of mixed sign. 

Indeed, it is easy to see that a Dirac sequence of the form $\frac{1}{\varepsilon^2}\chi(\frac{x}{\varepsilon})$ has integral and $L^1$ norm independent of $\varepsilon$, but the $H^{-1}$ norms blow up with $\varepsilon\to0$ unless $\int_{\R^2}\chi(x)\dd x=0$. The latter is the case for a \emph{dipole}, as we employ it in our convex integration scheme.

It is thus a remarkable observation that the same object that obstructs existence via compactness enables existence via convex integration. (One feels reminded of Villani's presentation of convex integration as somehow opposite to compensated compactness~\cite{Villani}.)

\subsection{Proof outline}
Roughly speaking, convex integration involves two steps. First, one needs a suitable \textit{subsolution}, where the defect is measured by the Reynolds stress $R$, and $R=0$ corresponds to a solution to \eqref{eq:E} (Section \ref{sec:subsltn}). Second, given a subsolution, one constructs another subsolution with a smaller Reynolds stress (Section \ref{sec:convex-integration-scheme}). Then, iterating the second step yields an actual solution in the limit (see Section \ref{sec:proof-main-thm}). 

\textit{Step 1: Construction of subsolutions.} We first construct a sequence of exact solutions of Euler arising from mollifications of the initial velocity at different scales. We then glue these solutions on a sequence of time intervals accumulating at zero: the closer we are to the initial time, the finer the mollification scale is. This gluing generates an error of the form $\diverg R$. 
Our goal is then to show that $\|R(t)\|_{L^1}\to 0$ as $t\to 0$ and that the subsolution attains its initial data strongly in $L^2$. To obtain this, we need to balance the approximation scale with the length of the time interval. This is possible due to the fact that, for $\omega_0\in\mathcal{M}\cap H^{-1}$, its mollified version $\varphi_\eps \ast \omega_0$ satisfies (see Lemma \ref{lem:phiProperties})
\begin{align*}
    \eps^2 \|\varphi_\eps \ast \omega_0\|_{L^\infty}\to 0
    \qquad \text{as } \eps \to 0,
\end{align*}
which is an improvement of the classical mollification estimate $\eps^2 \|\varphi_\eps \ast \omega_0\|_{L^\infty}\lesssim \|\omega_0\|_{\mathcal{M}}$. This improvement allows us to find a suitable balance between how finely the initial datum is approximated and the length of the time interval on which we use the corresponding solution  before gluing to another one. Once the error is under control and the solution strongly approaches its initial data, we are left to show a uniform $L^1$ bound on the vorticity, which is a direct consequence of the transport structure.

\textit{Step 2: Iteration scheme.} Given a suitable starting subsolution $(u,R)$, we obtain an Euler solution by iteratively applying the following convex integration step (Proposition \ref{prop:iteration-step}): 
On $I=[a,b]\Subset (0,\infty)$, we construct a perturbation $w\in C(I;L^3)$ such that $(u+w,\tilde{R})$ is again a subsolution for a new stress $\tilde{R}$ with

\begin{equation}\label{intro:convex-int-step}
    \begin{aligned}
        &w(a)=w(b)=0,\quad \norm{\tilde{R}}_{L^\infty(I;L^1)}\leq \frac{1}{4}\norm{R}_{L^\infty(I;L^1)},\\&\norm{w}_{C(I;L^2)}+\norm{\curl w}_{C(I;L^1)}\leq C\norm{R}_{L^\infty(I;L^1)}^{1/2}.
    \end{aligned}
\end{equation}
Next to vanishing stress, this ensures that the partial sums of the perturbations are a Cauchy sequence. Especially, the vorticity increments are summable in $L^1$, which guarantees that the limit vorticity is a finite measure. For $[2^j,2^{j+1}]$ and $j\in\Z$, we apply the local iteration step and join the perturbations, which is possible as they vanish at the endpoints. The resulting subsolutions converge to an Euler solution, and the prescribed initial value is conserved as $R(t)\to0$ for $t\to0$. Lastly, the uniform vorticity bound for positive times in $L^1$  ensures weak*-continuity of the vorticity in $\mathcal{M}(\R^2)$ up to the initial time.

\subsection{Convex integration in the style of \cite{BCK26E}}\label{subsec:comparison}
Historically speaking, vorticity in $L^1$ poses a problem in convex integration as the perturbations $w$ are usually highly-oscillating (see, for more details, \cite[$\S$ 1.2]{BC23}). Only recently, Bru\`e--Colombo--Kumar solved in \cite{BCK26E} this issue by introducing a new building block based on the Lamb--Chaplygin dipole, which we denote by $D$ (Section \ref{subsection:dipole}). In simple terms, $D-e_1$ is a steady Euler solution and after modulating the strength, the dipole is an \textit{almost Euler solution} with a suitable force. Compared to the present setting, Bru\`e--Colombo--Kumar worked on the Torus $\T^2$ and controlled vorticity in $L^p$ for some small $p>1$. Starting from the same Lamb--Chaplygin dipole, we build a convex integration scheme on the whole space $\R^2$ with vorticity control in $L^1$. The latter allows a simplified architecture, as the $L^1$ norm of vorticity is preserved under concentration.

For a fixed radius $r>0$ (time-dependent in \cite{BCK26E}) and direction $\xi\in \mathbb{S}^1$, we rescale the dipole $D_{r,\xi}(x):=\frac{1}{r}O_\xi D\left(\frac{1}{r}O_\xi^Tx\right)$, where $O_\xi$ is the rotation matrix $O_\xi e_1=\xi$. To vary the strength and move the dipole in space, we introduce the amplitude $\eta(t)$ and the center $X(t)$, and set the principal perturbation as 
\begin{equation*}
    v(t,x):=\eta(t)D_{r,\xi}(x-X(t)).
\end{equation*}
By imposing $X'(t)=\eta(t)\xi/r$, $v$ solves
\begin{equation*}
    \partial_tv+\diverg(v\otimes v)+\nabla p_v=U+\diverg F,\quad \norm{F}_{L^\infty_tL^1_x}\ll\norm{R}_{L^\infty_tL^1_x}.
\end{equation*}
By itself, the force $U$ cannot directly cancel a general Reynolds stress, as it is localized around the moving dipole and hence is too concentrated. To overcome this, we consider the time average $\overline{U}$ (as in \cite{BCK26E}) over short time intervals, which suffers less from concentration if the center $X$ moves fast enough. The intervals have length proportional to $1/N$, where $N$ is the free parameter we fix in the end. In order to replace $U$ by $\overline{U}$, we introduce a time correction $z$ (Section \ref{subsec:time-correction}) that solves
\begin{equation*}
    \partial_tz+U+\nabla p_z=\overline{U}=:\diverg A.
\end{equation*}
The whole perturbation is then $w=v+z$, leading to the new Reynolds stress $\tilde{R}\approx R+A$ up to small error terms. Next, we approximate $-R$, up to a scalar pressure term $q$, by a sum of rank-one tensors, with supports in squares $Q_j$, and equally weighted copies $f_j$ of a common profile $f$ (Section \ref{subsec:geometric-decomposition}),
\begin{equation*}
    -R+qI_2\approx \sum_jf_j \mathbf{1}_{Q_j}\xi_j\otimes\xi_j.
\end{equation*}
During each local averaging interval, the dipole passes through each square along $N$ parallel strips, varying $\eta$ to match $f$ in the time average. To preserve the time continuity of $w$, we demand that $\eta$ vanish at the start and the end of each strip, allowing the center $X$ to jump to the next strip. For simplicity, we chose $N$ for time and space partition. In the end, increasing $N$ improves the approximations, and thus choosing $N$ large enough ensures \eqref{intro:convex-int-step}.
\begin{figure}[H]
    \centering
    \resizebox{\linewidth}{!}{\input{dipole_crossings.tikz}}
    \caption{Dipole motion during one averaging interval.\protect\footnotemark[1]}
\end{figure}
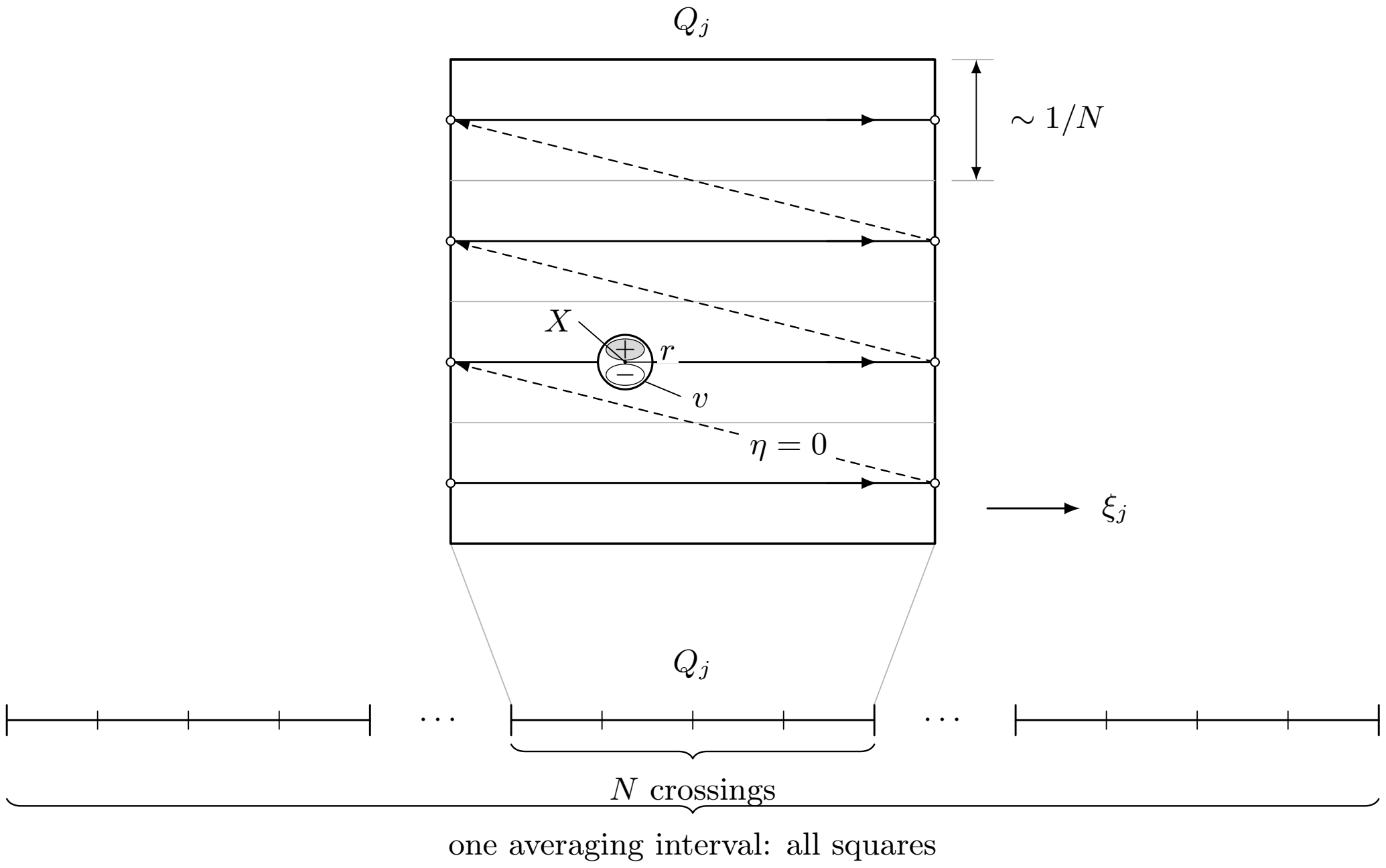
\footnotetext[1]{Created with ChatGPT}
\subsection{AI statement and acknowledgments}
The initial proof of Theorem \ref{thm:main} was found through interactions with OpenAI's ChatGPT Astra 6.0 on October 8, 2026. A link to the initial output and the prompt with timestamp can be found here \cite{2DEulerSources}. This manuscript is the result of a reading group on the AI-generated material together with Alessandro Violini, whom we sincerely thank for fruitful discussions and insights. Also, we would like to thank Helena Nussenzveig Lopes for helpful remarks.

During the write-up of the manuscript, we became aware of Siran Li's preprint \cite{Li2026} that appeared on arXiv on November 29, 2026. Our work developed independently and follows the strategy in \cite{2DEulerSources}.

E.~W.~was supported by the DFG Priority Programme 2410 CoScaRa, project no.~525716336.
\section{Construction of subsolutions}\label{sec:subsltn}
We consider the initial data
\begin{align}\label{eq:ID}
    \omega_0 \in \mathcal{M}(\R^2) \cap H^{-1}(\R^2), \quad u_0 = K \ast \omega_0.
\end{align}
The goal of this section is to show that there exists a pair $(u,R)$, with $R$ a symmetric tensor, that solves the Euler-Reynolds system
\begin{align}\label{eq:ER}\tag{E-R}
    \begin{cases}
        \partial_t u + \diverg (u \otimes u) + \nabla p = \diverg R \\
        \diverg u =0
    \end{cases}
\end{align}
with initial data \eqref{eq:ID}. All the properties we need on $(u,R)$ are stated in the following proposition.

\begin{prop}\label{prop:ExSubsol}
    Let $(\omega_0,u_0)$ be as in \eqref{eq:ID}. Then there exists a solution $(u,p,R)$ of \eqref{eq:ER} with the following properties:
    \begin{align}
        &u -u_0 \in C([0,\infty); L^2), \quad &&(u -u_0)(0) = 0\\
        & R \in C([0,\infty); L^1), \quad && R(0) =0
        \\& u \in C((0,\infty);L^3) \quad && \curl u \in C((0,\infty);L^1)
    \end{align}
    Moreover, there exists $C>0$ such that
    \begin{align}\label{eq:LinftyL1}
        \sup_{t>0} \|\curl u (t)\|_{L^1} \leq C
    \end{align}
    
    For $t>0$, we have $u(t) = K \ast \curl u (t)$. If $\omega_0 \in L^1$, then $\curl u$ also belongs to $C([0,\infty); L^1)$ and takes the value $\omega_0$ at $t=0$.
\end{prop}

\subsection{Properties of the mollification kernel.}
Throughout this subsection, we fix a smooth, compactly supported radial kernel $\varphi$ with
\begin{align}\label{eq:bproperties}
    \int_{\R^2} \varphi(x) \dd x=1, \qquad \int_{\R^2} |x|^2 \varphi(x) \dd x = 0
\end{align}
and denote its rescaling by $\varphi_\eps(x) = \eps^{-2}\varphi(x/\eps)$. We allow $\varphi$ to change sign so that its second moment can vanish. Now we state two families of properties. The first one does not depend on the particular structure in \eqref{eq:bproperties}, while for the second one the null second moment is necessary.

\begin{lem}\label{lem:phiProperties}
    Consider initial data of the form \eqref{eq:ID}. Then
    \begin{align}\label{eq:eeps}
        \theta(\eps) := \eps^2 \|\varphi_\eps \ast \omega_0\|_{L^\infty} \to 0,
        \qquad \|(\varphi_\eps \ast u_0) - u_0\|_{L^2} \to 0.
    \end{align}
    There are symmetric tensors $B_\eps \in C^\infty_c$ and a constant $C>0$ such that
    \begin{align}\label{eq:Bsymm}
        \diverg B_\eps = K \ast (\varphi_\eps - \varphi_{\eps/2}),\qquad 
        \|B_\eps\|_{L^1} \leq C \eps^2, \qquad
        \|\diverg B_\eps\|_{L^{3/2}} \leq C \eps^{1/3}.
    \end{align}
\end{lem}
\begin{proof}
    To show that $\theta(\eps) \to 0$, we use the assumption that $\omega_0 \in H^{-1}$. For a general finite measure, the convolution bound only gives $\theta(\eps) \lesssim \|\omega_0\|_{\mathcal{M}}$. We recall that every finite atomless measure $\mu$ satisfies
    \begin{align}\label{eq:atomless}
        \lim_{r \to 0} \sup_{x \in \R^2} |\mu|(B_r(x)) = 0
    \end{align}
    (see \cite[Equation (2.21)]{Gallay2012}). Since $\omega_0 \in \mathcal{M} \cap H^{-1}$, it is atomless. If $\supp \varphi \subset B_R(0)$, then
    \begin{align*}
        \theta(\eps)
        &= \eps^2 \sup_{x \in \R^2} |(\varphi_\eps \ast \omega_0)(x)|
        = \sup_{x \in \R^2} \left|\int_{\R^2} \varphi\left(\frac{x-y}{\eps}\right) \dd \omega_0(y)\right| \leq \|\varphi\|_{L^\infty} \sup_{x \in \R^2} |\omega_0|(B_{R\eps}(x)),
    \end{align*}
    which tends to zero by \eqref{eq:atomless}. To complete the proof of \eqref{eq:eeps}, we pass to Fourier variables.
    \begin{align*}
        \|(\varphi_\eps \ast u_0) - u_0\|^2_{L^2}
        &= \frac{1}{(2\pi)^2} \int_{\R^2} \frac{|1-\hat{\varphi}(\eps \xi)|^2}{|\xi|^2} |\hat{\omega}_0(\xi)|^2 \dd \xi \\
        &\lesssim \int_{|\xi|\leq 1} \frac{|1-\hat{\varphi}(\eps \xi)|^2}{|\xi|^2} |\hat{\omega}_0(\xi)|^2 \dd \xi
        + \int_{|\xi|\geq 1} \frac{|1-\hat{\varphi}(\eps \xi)|^2}{|\xi|^2} |\hat{\omega}_0(\xi)|^2 \dd \xi.
    \end{align*}
    For the inner part, notice that, since $\varphi$ has integral one,
    \begin{align*}
        |1-\hat{\varphi}(\eps \xi)|
        = \left|\int_{\R^2} (e^{-i x\cdot\eps\xi}-1)\varphi(x) \dd x\right|
        \leq \eps |\xi| \int_{\R^2} |x|\,|\varphi(x)| \dd x,
    \end{align*}
    which gives
    \begin{align*}
        \int_{|\xi|\leq 1} \frac{|1-\hat{\varphi}(\eps \xi)|^2}{|\xi|^2} |\hat{\omega}_0(\xi)|^2 \dd \xi
        \lesssim \eps^2 \int_{|\xi|\leq 1} |\hat{\omega}_0(\xi)|^2 \dd \xi
        \lesssim \eps^2 \|\omega_0\|_{H^{-1}}^2 \to 0.
    \end{align*}
    For the outer part, we have
    \begin{align*}
        \int_{|\xi|\geq 1} \frac{|1-\hat{\varphi}(\eps \xi)|^2}{|\xi|^2} |\hat{\omega}_0(\xi)|^2 \dd \xi
        \lesssim \int_{|\xi|\geq 1} |1-\hat{\varphi}(\eps \xi)|^2 \frac{|\hat{\omega}_0(\xi)|^2}{1+|\xi|^2} \dd \xi.
    \end{align*}
    The right-hand side converges to zero by dominated convergence, since $\hat{\varphi}(\eps\xi) \to 1$ for every $\xi$, $|1-\hat{\varphi}(\eps\xi)| \leq 1+\|\varphi\|_{L^1}$, and $\omega_0 \in H^{-1}$.

    We turn to the construction of $B_\eps$. We recall that if $g \in C^\infty_c$ is radial and has integral zero, then $\Delta f = g$ has a radial solution $f \in C^\infty_c$, which we denote by $\Delta^{-1}g$. Since $\varphi_1-\varphi_{1/2} \in C^\infty_c$ is radial and has integral zero, $\Delta^{-1}(\varphi_1-\varphi_{1/2})$ is also radial and belongs to $C^\infty_c$. Moreover, integrating by parts and using $\Delta |x|^2 = 4$, we have
    \begin{align*}
        \int_{\R^2} \Delta^{-1}(\varphi_1-\varphi_{1/2})(x) \dd x
        = \frac{1}{4} \int_{\R^2} (\varphi_1-\varphi_{1/2}) |x|^2 \dd x,
    \end{align*}
    which is zero by \eqref{eq:bproperties}. Since $\Delta^{-1}(\varphi_1-\varphi_{1/2})$ also has integral zero, we can repeat the argument. Thus $\Delta^{-2}(\varphi_1-\varphi_{1/2})$ is smooth, radial, and compactly supported. We then set
    \begin{align*}
        B_1 = 2 \mathrm{sym} \nabla \nabla^\perp \Delta^{-2}(\varphi_1-\varphi_{1/2}).
    \end{align*}
    Clearly, $\diverg B_1 = \nabla^\perp \Delta^{-1}(\varphi_1-\varphi_{1/2}) = K \ast (\varphi_1-\varphi_{1/2})$. Finally, we set $B_\eps(x) = B_1(x/\eps)$ and obtain the claimed identity and estimates.
\end{proof}
\subsection{Proof of the Proposition \ref{prop:ExSubsol}.}
The proof is divided into three macro-steps. In the first one, we define by mollification and gluing the triple $(u,p,R)$ solution of \eqref{eq:ER}. In the second, we show the properties of $(u,p,R)$ stated in Proposition \ref{prop:ExSubsol} under an assumption on the mollification scale. In the third one, we show that such a a scale exists.

\textbf{Step 1.}

Fix $t_n = 4^{1-n}$ for $n\geq 1$ and a mollification scale $\eps_n$ that will be specified later on. Then we define $u_n$ the solution of Euler arising from the smooth data $u_n(0):=u_0 \ast \varphi_{\eps_n}$ (see  \ref{lem:Yudov}) and denote with $\omega_n =\curl u_n$ its vorticity and with $p_n$ its pressure. 

On each interval $I_n := [t_{n+1}, t_n]$ we join $u_{n+1}$ and $u_n$ by setting
\begin{align*}
    u(t) = \chi_n(t) u_{n}(t)+ (1-\chi_n(t)) u_{n+1}(t).
\end{align*}
Here $0\leq\chi_n\leq 1$ is smooth and equal to zero in a neighborhood of $t_{n+1}$ and equal to one in a neighborhood $t_n$. Since $\chi_n$ does not depend on the space variable we have that $\diverg u = 0$. The function $u$ is not an exact solution of Euler and denoting with $\delta u_n := u_n - u_{n+1}$ we have 
\begin{align}\label{eq:fristdec}
    \partial_t u + \diverg (u\otimes u) + \nabla (\chi_n p_n + (1-\chi_n) p_{n+1})= \chi_n^\prime \; \delta u_n - \diverg ( \chi_n (1-\chi_n)  \; \delta u_n \otimes \delta u_n)
\end{align}
The last addend of the right hand side is a divergence of a symmetric tensor while for the first one we have
\begin{align*}
    \delta u_n (t)  = \delta u_n(0) - \diverg  \int_0^t ( u_n \otimes u_n  - u_{n+1} \otimes u_{n+1} ) (s)  \dd s - \nabla\int_0^t  (p_n - p_{n+1})(s) \dd s .
\end{align*}
This further expansion shows that, apart from $\delta u_n(0)$, all the right hand side of \eqref{eq:fristdec} is of the form divergence of a symmetric tensor plus a gradient. 

To study $\delta u_n(0)$ we first decompose as follows:
\begin{align}\label{eq:initdeltau}
    \delta u_n(0)
    &= u_0 \ast \varphi_{\eps_n} - u_0 \ast \varphi_{\eps_{n+1}} = \bigl(u_0 \ast \varphi_{\eps_n} - u_0\bigr)
       - \bigl(u_0 \ast \varphi_{\eps_{n+1}} - u_0\bigr).
\end{align}
Then we use Lemma \ref{lem:phiProperties}:
\begin{align*}
    u_0 \ast \varphi_{\eps_n} - u_0
    &= \bigl(u_0 \ast \varphi_{\eps_n}
             - u_0 \ast \varphi_{\eps_n/2}\bigr)
       + \bigl(u_0 \ast \varphi_{\eps_n/2} - u_0\bigr)\\
    &= \diverg\bigl(B_{\eps_n} \ast \omega_0\bigr)
       + \bigl(u_0 \ast \varphi_{\eps_n/2} - u_0\bigr)\\
    &= \diverg\bigl(B_{\eps_n} \ast \omega_0\bigr)
       + \diverg\bigl(B_{\eps_n/2} \ast \omega_0\bigr)
       + \bigl(u_0 \ast \varphi_{\eps_n/4} - u_0\bigr)
\end{align*}
and, iterating the scheme, since $u_0 \ast \varphi_\eps \to u_0$ in $L^2_{\mathrm{loc}}$ we get
\begin{align*}
    u_0 \ast \varphi_{\eps_n} - u_0
    &= \sum_{k=0}^\infty
       \diverg\bigl(B_{\eps_n 2^{-k}} \ast \omega_0\bigr).
\end{align*}
Inserting this formula twice in \eqref{eq:initdeltau} gives
\begin{align*}
    \delta u_n(0)
    &= u_0 \ast \varphi_{\eps_n} - u_0 \ast \varphi_{\eps_{n+1}}= \diverg\left[
        \sum_{k=0}^\infty \left(B_{\eps_n 2^{-k}} - B_{\eps_{n+1} 2^{-k}}\right)  \ast \omega_0 \right]  =: \diverg  B_n.
\end{align*}
Now $B_n$ is a symmetric tensor and using Young's inequality and the estimates of Lemma \ref{lem:phiProperties} we have
\begin{align*}
    \| B_n\|_{L^1} & \leq \sum_{k=0}^\infty \| \left(B_{\eps_n 2^{-k}} - B_{\eps_{n+1} 2^{-k}}\right)  \ast \omega_0\|_{L^1} \leq \|\omega_0\|_{\mathcal{M}} \;\sum_{k=0}^\infty \| B_{\eps_n 2^{-k}} \|_{L^1} + \| B_{\eps_{n+1} 2^{-k}} \|_{L^1} \\  & \lesssim  \sum_{k=0}^\infty (\eps^2_n 2^{-2k}  +  \eps^2_{n+1} 2^{-2k} )\lesssim  \eps^2_n   +  \eps^2_{n+1} 
\end{align*}
and similarly $\| \delta u_n (0)\|_{L^{3/2}} \lesssim  \eps^{1/3}_n   +  \eps^{1/3}_{n+1}   $. 

In summary, we have proved that there exists a symmetric tensor $B_n$ such that
\begin{align}\label{eq:Bnprop}
      \delta u_n(0) = \diverg B_n, \qquad 
      \| B_n\|_{L^1} \lesssim \eps^2_n   +  \eps^2_{n+1}, \qquad \| \delta u_n (0)\|_{L^{3/2}} \lesssim  \eps^{1/3}_n   +  \eps^{1/3}_{n+1}
\end{align}
and \eqref{eq:ER}  holds with $(u,p,R)$ defined as 
\begin{align*}
    u(t) &= \chi_n(t) u_{n}(t)+ (1-\chi_n(t)) u_{n+1}(t) \\ p(t) & =  \chi_n(t) p_n (t)+ (1-\chi_n(t))p_{n+1}(t) + \chi^\prime_n(t)\int_0^t (p_n - p_{n+1})(s) \dd s \\ R(t) & = - \chi_n (1-\chi_n) \delta u_n(t) \otimes \delta u_n (t) + \chi^\prime_n(t) B_n - \chi^\prime_n(t)\int_0^t (u_n \otimes u_n - u_{n+1} \otimes u_{n+1}) (s) \dd s
\end{align*}
for every $t \in [t_{n+1}, t_n]$. For $t\geq t_1=1$, continue with $(u,p,R)(t)=(u_1(t),p_1(t),0)$.

\textbf{Step 2.}
By Lemma \ref{lem:Yudov} and the construction $u-u_0$, $u$  are continuous for positive times with values in $L^2$ and $L^3$ respectively. Indeed in each time interval $I_n$ these functions are continuous and they agree at the joining times. Since also $R$ is a combination of $(u_n)_{n\in \N}$ we have $R \in C((0,\infty);L^1( \R^2))$. The delicate points are the two continuities at zero:
\begin{align}\label{eq:delicatecond}
    \| u(t) -u_0 \|_{L^2} \to 0, \qquad \|R(t) \|_{L^1} \to 0 
\end{align}
To show \eqref{eq:delicatecond} we assume that there exists a sequence $(\eps_n)_{n\in \N}$ such that
\begin{align}\label{eq:assuepsn}\tag{Scales}
   \lim_{n \to \infty} \frac{\eps^2_n}{t_n}  = 0, \qquad   \lim_{n \to \infty}  t_n \| \omega_n(0)  \|_{L^\infty}   = 0.
\end{align}
From now on we omit the constants that depend on $\| \omega_0 \|_{\mathcal{M}}$ for readability.

\underline{First estimate of \eqref{eq:delicatecond}.} Let $t \in I_n$, then by convexity,
\begin{align}\label{eq:splitu}
    \| u(t) - u_0 \|_{L^2} & \leq   \| u_n(t) - u_0 \|_{L^2}   +   \| u_{n+1}(t) - u_0 \|_{L^2}.
\end{align}
For simplicity, we only cover the first addend; the second one follows in the exact same way. By triangle inequality and \eqref{eq:Lipcont} we have
\begin{align}\label{eq:intermCont}
\begin{aligned}
      \sup_{t \leq t_n}\| u_n(t) - u_0 \|_{L^2}  &  \leq   \sup_{t \leq t_n} \| u_n(t) - u_n(0) \|_{L^2} +  \| u_n(0) - u_0 \|_{L^2} \\ &\lesssim  t_n (1+ \|\omega_n(0) \|_{L^\infty})  +   \| u_n(0) - u_0 \|_{L^2}
\end{aligned}
\end{align}
which converges to zero when $n\to \infty$ by \eqref{eq:assuepsn} and the second limit in \eqref{eq:eeps}. This proves that
\begin{align*}
    \lim_{n\to \infty} \sup_{t \in I_n} \| u(t) - u_0\|_{L^2} = 0
\end{align*}
which is equivalent to the first estimate in \eqref{eq:delicatecond}.
To check the continuity of $R$ we need to verify the continuity of $\delta u_n(t)$ at time zero in the $L^2$ and $L^{3/2}$ norm. For the first one notice that
\begin{align*}
    \sup_{t\leq t_n} \| \delta u_n(t) \|_{L^2}  \leq  \sup_{t\leq t_n} \| u_n(t) -u_0 \|_{L^2} +  \sup_{t\leq t_n} \|  u_0 - u_{n+1}(t)\|_{L^2}
\end{align*}
and we have proved in \eqref{eq:intermCont} that both terms of the right-hand side converge to zero for $n \to \infty$. Then
\begin{align}\label{eq:L2cont}
       \lim_{n\to \infty} \sup_{t \leq t_n} \| \delta u_n(t) \|_{L^2}  =0.
\end{align}
Similarly, by \eqref{eq:Lipcont} and \eqref{eq:Bnprop}, we have
\begin{align*}
     \sup_{t\leq t_n} \| \delta u_n(t) \|_{L^{3/2}} & \leq  \sup_{t\leq t_n} \|  u_n(t) -u_n(0) \|_{L^{3/2}}  +  \ \| \delta u_n(0) \|_{L^{3/2}} +  \sup_{t\leq t_n} \|  u_{n+1}(t) -u_{n+1}(0) \|_{L^{3/2}}  \\  & \lesssim t_n (1+ \|\omega_n(0) \|_{L^\infty}+\|\omega_{n+1}(0) \|_{L^\infty}  )  +  \eps_n^{1/3} + \eps_{n+1}^{1/3}
\end{align*}
which converges to zero by \eqref{eq:assuepsn}. In particular we have
\begin{align}\label{eq:L3/2cont}
       \lim_{n\to \infty} \sup_{t \leq t_n} \| \delta u_n(t) \|_{L^{3/2}}  =0.
\end{align}

\underline{Second estimate of \eqref{eq:delicatecond}.}
We assume that $\| \chi^\prime_n (t) \|_{L^\infty} \lesssim t_n^{-1}$ and using \eqref{eq:Bnprop} we have 
\begin{align*}
    \sup_{t \in I_n}\| R(t) \|_{L^1} \lesssim \sup_{t\leq t_n}\| \delta u_n(t) \|_{L^2}^2+  \frac{\eps_n^2+\eps_{n+1}^2}{t_n} + \sup_{t \leq t_n} \| (u_n \otimes u_n - u_{n+1}\otimes u_{n+1})(t)\|_{L^1}.
\end{align*}
The first addend converges to zero by \eqref{eq:L2cont} and the second one by \eqref{eq:assuepsn}. For the last term, dropping the time dependence, we have
\begin{align*}
    \| u_n & \otimes u_n - u_{n+1}\otimes u_{n+1}\|_{L^1} \leq \| \delta u_n \otimes u_n\|_{L^1} + \| u_{n+1} \otimes \delta u_n\|_{L^1} 
\end{align*}
We just estimate the first term since the second is specular. We have
\begin{align*}
        \| \delta u_n \otimes u_n\|_{L^1} & \leq   \| \delta u_n \otimes (u_n -   u_0 \ast \varphi_{\eps_0})\|_{L^1}  + \| \delta u_n \otimes ( \varphi_{\eps_0} \ast u_0)\|_{L^1} \\& \leq   \| \delta u_n \|_{L^2}  \| u_n -   u_0 \ast \varphi_{\eps_0}\|_{L^2}  + \| \delta u_n \|_{L^{3/2}} \|  \varphi_{\eps_0} \ast u_0\|_{L^3}.
\end{align*}
By \eqref{eq:L2cont} and \eqref{eq:L3/2cont} we have that $ \| \delta u_n \|_{L^2}  \to 0$ and $\| \delta u_n \|_{L^{3/2}}  \to 0$. So we have to verify that $ \| u_n -   u_0 \ast \varphi_{\eps_0}\|_{L^2}$ and $\|  \varphi_{\eps_0} \ast u_0\|_{L^3}$ are uniformly bounded.
Indeed
\begin{align*}
    \| u_n(t) -   u_0 \ast \varphi_{\eps_0}\|_{L^2}  \leq  \| u_n(t) -   u_n(0) \|_{L^2}+  \| u_n(0) -   u_0 \|_{L^2} +  \| u_0 -   u_0 \ast \varphi_{\eps_0}\|_{L^2},
\end{align*}
where the first addend converges to zero by \eqref{eq:intermCont}, the second one by \eqref{eq:eeps} and the last one is bounded also by \eqref{eq:eeps}. Finally $  \|  \varphi_{\eps_0} \ast u_0\|_{L^3} $ is uniformly bounded by \eqref{eq:cont}.

\underline{Continuity of the vorticity.} We recall that by construction
\begin{align*}
    \omega  (t) = \chi_{n}(t) \omega_n(t) + (1-\chi_{n}(t)) \omega_{n+1}(t).
\end{align*}
Clearly $\omega \in C((0,\infty);L^1)$ and by Lemma \ref{lem:Yudov} we have
\begin{align*}
    \sup_{t\in I_n} \| \omega (t)\|_{L^1} & \leq   \sup_{t>0} \| \omega_n (t)\|_{L^1} +   \sup_{t>0} \| \omega_{n+1} (t)\|_{L^1} \\ & =   \| \omega_n (0)\|_{L^1} +  \| \omega_{n+1} (0)\|_{L^1}   \leq \| \omega_0 \|_{\mathcal{M}}  (\| \varphi_{\eps_n} \|_{L^1} +  \| \varphi_{\eps_{n+1}} \|_{L^1}) 
\end{align*}
which is bounded uniformly in $n$. For $t =0$ if $\omega_0 \in L^1$ we use that $\omega_n (t)= \omega_n(0) \circ X^{-1}_{n}(t)$ and the triangle inequality
\begin{align*}
    \| \omega_n (t) - \omega_0 \|_{L^1} & \leq   \| \omega_n (t) - \omega_0 \circ X_n(t)^{-1} \|_{L^1}  +   \| \omega_0 \circ X_n(t)^{-1}  - \omega_0 \|_{L^1} \\  & \leq   \| \omega_n(0) - \omega_0 \|_{L^1}  +   \| \omega_0 \circ X_n(t)^{-1}  - \omega_0 \|_{L^1}.
\end{align*}
Then $\| \omega_n(0) - \omega_0 \|_{L^1} $ converges to zero by mollification properties while for the other term we consider $g^\delta \in C^\infty_c$ a regularization of $\omega_0$ and we split as follows
\begin{align*}
    \| \omega_0 \circ X_n(t)^{-1}  - \omega_0 \|_{L^1} & \leq    \| (\omega_0 - g^\delta) \circ X_n(t)^{-1} \|_{L^1} + \| g^\delta \circ  X_n(t)^{-1}    -g^\delta \|_{L^1}+  \| g^\delta   - \omega_0 \|_{L^1} \\ & = 2  \| \omega_0 - g^\delta \|_{L^1} + \| g^\delta \circ  X_n(t)^{-1}    -g^\delta \|_{L^1}.
\end{align*}
By the chain rule 
\begin{align*}
     g^\delta(X_n(t,x)) - g^\delta(x) = \int_0^t \nabla g^\delta(X_n(s,x)) \cdot u_n(s,X_n(s,x)) \dd s
\end{align*}
and so, for every $\delta>0$, we have by \eqref{eq:velocityandpressure}
\begin{align*}
\sup_{t \leq t_n}\| \omega_n (t) - \omega_0 \|_{L^1} & \leq \| \omega_n (0) - \omega_0 \|_{L^1}+ 2  \| \omega_0 - g^\delta \|_{L^1} +\| \nabla g^\delta \|_{L^1} \int_0^{t_n}  \|u_n(s)\|_{L^\infty}\dd s \\ & \leq \| \omega_n (0) - \omega_0 \|_{L^1}+ 2  \| \omega_0 - g^\delta \|_{L^1} + \| \nabla g^\delta \|_{L^1}t_n (1+\| \omega_n(0)\|_{L^\infty}^{1/2}).
\end{align*}
The last addend converges to zero by \eqref{eq:assuepsn} and so 
\begin{align*}
    \lim_{n \to \infty}\sup_{t \leq t_n}\| \omega_n (t) - \omega_0 \|_{L^1}  \leq 2  \| \omega_0 - g^\delta \|_{L^1}
\end{align*}
which can be made arbitrarily small and we obtain $\| \omega_n (t) -\omega_0 \|_{L^1} \to 0$. Again by convexity, we have $\| \omega (t) -\omega_0 \|_{L^1} \to 0$ 

\textbf{Step 3.} In this step, we show that the scales $(\eps_n)_{n \in \N}$ can be chosen to satisfy \eqref{eq:assuepsn}. If $\omega_0=0$, we may take $\eps_n=t_n$. We therefore assume that $\omega_0\ne0$. First, we notice that the product of the two terms in \eqref{eq:assuepsn} is
\begin{align*}
    \frac{\eps_n^2}{t_n}\, t_n \|\omega_n(0)\|_{L^\infty}
    = \eps_n^2 \|\omega_0 \ast \varphi_{\eps_n}\|_{L^\infty}
    = \theta(\eps_n),
\end{align*}
which converges to zero by \eqref{eq:eeps} provided that $\eps_n\to0$. Hence, if for every sufficiently large $n$ we can find a solution $\gamma=\gamma(n)>0$ of
\begin{align}\label{eq:equalityass}
    \frac{\gamma^2}{t_n} = t_n \|\omega_0 \ast \varphi_\gamma\|_{L^\infty}
\end{align}
with $\gamma(n)\to0$, then setting $\eps_n:=\gamma(n)$ ensures that \eqref{eq:assuepsn} holds. To show the existence of such a $\gamma$, fix $n$ and define
\begin{align*}
    f(\eps) = \frac{t_n^2}{\eps^2} \|\omega_0 \ast \varphi_\eps\|_{L^\infty}.
\end{align*}
Since $\omega_0 \ast \varphi_\eps \to \omega_0 \ne 0$ in distributions, there exist $\eps_*>0$ and $c>0$ such that
$\|\omega_0 \ast \varphi_\eps\|_{L^\infty}\geq c$ for $0<\eps\leq\eps_*$. Moreover, by \eqref{eq:eeps}, there exists $\eps^\prime>0$ such that
$\eps^2\|\omega_0 \ast \varphi_\eps\|_{L^\infty}<1$ for $0<\eps\leq\eps^\prime$.

Take $n$ large enough that $t_n^2<\min\{c,\eps_*\}$ and $\sqrt{t_n}<\eps^\prime$. Then
\begin{align*}
    f(t_n^2)
    = \frac{\|\omega_0 \ast \varphi_{t_n^2}\|_{L^\infty}}{t_n^2}
    \geq \frac{c}{t_n^2}>1,
    \qquad
    f(\sqrt{t_n})
    = t_n \|\omega_0 \ast \varphi_{\sqrt{t_n}}\|_{L^\infty}<1.
\end{align*}
Since $f$ is continuous on $[t_n^2,\sqrt{t_n}]$, there exists
$\gamma(n)\in(t_n^2,\sqrt{t_n})$ such that $f(\gamma(n))=1$.
Since $\gamma(n)<\sqrt{t_n}\to0$, setting $\eps_n:=\gamma(n)$ gives
\eqref{eq:assuepsn}. The finitely many remaining scales can be chosen
arbitrarily.
\section{Convex integration scheme}\label{sec:convex-integration-scheme}
The goal of this section is to show the following iteration step.
\begin{prop}\label{prop:iteration-step}
    Let $I=[a,b]\Subset (0,\infty)$. Suppose $(u,R)$ solves \eqref{eq:ER} with $u\in C(I;L^3)$ and $R$ piecewise continuous into $L^1$, i.e., there exists a finite partition $a=t_0<\cdots<t_N=b$ such that $R=R_j$ on $(t_{j-1},t_j)$ with $R_j\in C([t_{j-1},t_j];L^1)$. Then there exist $w\in C(I;L^2\cap L^3)$ with $\curl w\in C(I;L^1)$ and $\tilde{R}$ piecewise continuous into $L^1$ such that $(u+w,\tilde{R})$ solves \eqref{eq:ER} and
    \begin{align*}
        &w(a)=w(b)=0,\quad \norm{\tilde{R}}_{L^\infty(I;L^1)}\leq \frac{1}{4}\norm{R}_{L^\infty(I;L^1)},\\&\norm{w}_{C(I;L^2)}+\norm{\curl w}_{C(I;L^1)}\leq C\norm{R}_{L^\infty(I;L^1)}^{1/2},
    \end{align*}
    where the constant $C>0$ is independent of $I$, $u$ and $R$.
\end{prop}
\subsection{Lamb--Chaplygin dipole}\label{subsection:dipole}
Following \cite{BCK26E}, our principal perturbation is based on the Lamb--Chaplygin dipole \cite{Lamb1924,MVH1994}:
\begin{equation}\label{eq:lamb-chaplygin-dipole}
    D(x):=\nabla^\perp(x_2h(\abs{x})),\quad h(\abs{x})=\begin{cases}
        -1+\frac{2J_1(\beta\abs{x})}{\beta\abs{x}J'_1(\beta)},&0\leq\abs{x}< 1,\\
        -\abs{x}^{-2},&\abs{x}\geq1,
    \end{cases}
\end{equation}
where $\beta$ is the first positive zero of the Bessel function $J_1$ (for more details, we refer to \cite{Watson1944}). In the subsequent lemma, we collect the properties of the dipole that are relevant to our construction. For a more comprehensive overview, we refer to \cite{BCK26E}.
\begin{lem}\label{lem:dipole}
    Let $D$ be defined as in \eqref{eq:lamb-chaplygin-dipole}. Then it holds that:
    \begin{align}
        \tag{i}&D\in C^1\cap L^p \quad\text{for any }p>1.\\ 
        \tag{ii}&\curl D\in L^1,\quad\supp(\curl D)\subseteq \overline{B_1(0)}.\\
        \tag{iii}& \begin{cases}
            -\partial_1 D+\diverg(D\otimes D)+\nabla p_D=0,\\
            \diverg D=0,
        \end{cases}\quad\text{for some scalar pressure }p_D.\\
        \tag{iv}&\exists W\in C^1_c:\quad D=2\pi\Le(We_1), \quad\supp W\subseteq \overline{B_1(0)},\quad\int_{\R^2}W\;dx=1.
    \end{align}
\end{lem}
\begin{proof}
    The Bessel equation is 
    \begin{equation*}
        s^2J_1''(s)+sJ_1'(s)+(s^2-1)J_1(s)=0\quad (s>0),
    \end{equation*}
    and $s\mapsto J_1(s)/s$ can be smoothly extended at $0$. Using $J_1(\beta)=0$, we obtain $h(1)=-1$, $h'(1)=2$, and $h''(1)=-6$, which match the value and the first two derivatives of $x\mapsto-\abs{x}^{-2}$ at $\abs{x}=1$; hence $D\in C^1$. Regarding integrability, $D$ is bounded on $B_1(0)$ and, for $\abs{x}\geq1$, we have
    \begin{equation*}
        D(x)=\nabla\left(-\frac{x_1}{\abs{x}^2}\right),\quad \abs{D(x)}=\abs{x}^{-2}.
    \end{equation*}
    Combined, this yields $D\in L^p$ for any $p>1$. If we set $q=x_2(h(\abs{x})+1)$, the Bessel equation gives for the vorticity
    \begin{equation}\label{eq:dipole-vorticity}
        \nabla^\perp q=D-e_1,\quad \curl D=-\beta^2 q \mathbf1_{B_1(0)},\quad q|_{\partial B_1(0)}=0.
    \end{equation}
    As the curl is compactly supported and continuous, it belongs to $L^1$. By definition, $D$ is divergence free. Using \eqref{eq:dipole-vorticity}, we obtain
    \begin{align*}
        -\partial_1D+\diverg(D\otimes D) &= -\partial_1D+ (D\cdot\nabla)D=((D-e_1)\cdot\nabla)D=((D-e_1)\cdot\nabla)(D-e_1)\\
        &=\frac{1}{2}\nabla(\abs{D-e_1}^2)+(\curl (D-e_1))(D-e_1)^\perp\\&=\nabla\underbrace{\left(\frac{\abs{D-e_1}^2}{2}+\frac{\beta^2q^2}{2}\mathbf1_{B_1(0)}\right)}_{=:-p_D} \quad\text{in distributions.}
    \end{align*}
    Due to the radiality of $h$, it holds that $x_2\partial_1h=x_1\partial_2h$ and thus we can write
    \begin{equation*}
        D(x)=-\diverg (xh(\abs{x})e_1+\nabla (x_1h(\abs{x})).
    \end{equation*}
    By setting 
    \begin{equation*}
        W(x):=-\frac{1}{2\pi}\diverg(xh(\abs{x})),
    \end{equation*}
    we have immediately $D=2\pi\Le(We_1)$, where $\Le$ denotes the Leray projection. For $\abs{x}\geq 1$, we get
    \begin{equation*}
        \diverg (xh(\abs{x}))=-\diverg \left(\frac{x}{\abs{x}^2}\right)=-\frac{1}{\abs{x}^2}+\frac{2x_1^2}{\abs{x}^4}-\frac{1}{\abs{x}^2}+\frac{2x_2^2}{\abs{x}^4}=0,
    \end{equation*}
    hence $\supp W\subseteq \overline{B_1(0)}$. Lastly, integration in polar coordinates gives
    \begin{equation*}
        \int_{\R^2}W\;dx=-\frac{1}{2\pi}\int_0^{2\pi}\int_0^1(2h(\rho)+\rho h'(\rho))\rho\;d\rho\;d\theta=-\int_0^1(2h(\rho)+\rho h'(\rho))\rho\;d\rho=-\left[\rho^2h(\rho)\right]^1_0=1.
    \end{equation*}
\end{proof}
To use the dipole in convex integration, we need to rotate, concentrate, and translate it. For radius $r>0$ and direction $\xi\in\mathbb{S}^1$, let $O_\xi$ be the rotation from $e_1$ to $\xi$, $O_\xi e_1=\xi$. We set
\begin{equation}\label{eq:scaled-dipole}
    D_{r,\xi}(x):=\frac{1}{r}O_\xi D\left(\frac{1}{r}O_\xi^Tx\right),\quad W_r(x):=\frac{1}{r^2}W\left(\frac{1}{r}x\right).
\end{equation}
The scaled versions satisfy
\begin{align*}
    \begin{cases}
            -\frac{1}{r}(\xi\cdot\nabla)D_{r,\xi}+\diverg(D_{r,\xi}\otimes D_{r,\xi})+\nabla p_{r,\xi}=0,\\
            \diverg D_{r,\xi}=0,\quad D_{r,\xi}=2\pi r\Le(W_r\xi),
        \end{cases}
\end{align*}
and have the sizes
\begin{equation*}
    \norm{D_{r,\xi}}_{L^p}=r^{2/p-1}\norm{D}_{L^p},\quad\norm{\curl D_{r,\xi}}_{L^1}=\norm{\curl D}_{L^1}.
\end{equation*}
Notably, $\norm{D_{r,\xi}}_{L^2}$ and $\norm{\curl D_{r,\xi}}_{L^1}$ are conserved, and $\norm{D_{r,\xi}}_{L^{3/2}}=r^{1/3}\norm{D}_{L^{3/2}}$ shrinks with respect to concentration.

For the actual perturbation, we introduce a continuous, piecewise $C^1$ amplitude $\eta:[a,b]\to\R$ to control the strength and localize the dipole in time, and a piecewise $C^1$ center $X:[a,b]\to\R^2$ to move the dipole in space. We later choose a corresponding partition of $[a,b]$, where $\eta$ is required to vanish at the endpoints and $X$ may jump at the endpoints.

The principal perturbation is now defined by
\begin{equation}\label{def:moving-dipole}
    v(t,x):=\eta(t)D_{r,\xi}(x-X(t)).
\end{equation}
We have 
\begin{equation*}
v\in C([a,b];L^p),\quad
\curl v\in C([a,b];L^1),
\quad 1<p<\infty,
\end{equation*}
and on each subinterval, for some pressure $p_v$,
\begin{equation}\label{eq:momentum-v}
    \partial_tv+\diverg(v\otimes v)+\nabla p_v= \eta'D_{r,\xi}(\cdot-X)+\eta\left(\frac{\eta}{r}\xi-X'\right)\cdot\nabla D_{r,\xi}(\cdot-X).
\end{equation}
Due to the continuity of $v$ at the subdivision points, \eqref{eq:momentum-v} holds globally in distributions. To eliminate the second term on the right-hand side, we choose the center $X$ to satisfy on each subinterval
\begin{equation*}
    X'(t)=\frac{\eta(t)}{r}\xi.
\end{equation*}
The remaining force $\eta'D_{r,\xi}(\cdot-X)$ will be used to reduce the Reynolds stress, but we need some preparation first. Up to a gradient, it agrees with $2\eta'\pi rW_r(\cdot-X)\xi$, which is concentrated around $X$. In general, the Reynolds stress need not be as concentrated. Also, if $\eta'\neq 0$, this localized force has a nonzero spatial integral; thus, it cannot be written as the divergence of an integrable tensor, even up to a gradient. However, the time average of the force can be written as a divergence, and we will use it to reduce the Reynolds stress. To replace the force by its average in the equation, we will later introduce another perturbation, a time correction. To keep this correction small, we first spread the force over a larger spatial radius $H>r$ and absorb the difference into the Reynolds stress.
\begin{lem}\label{lem:force-spreading}
    Let $0<r<H$ and $\xi\in\mathbb S^1$. For $D_{r,\xi}$ and $W_H$ defined as in \eqref{eq:scaled-dipole}, there exists a symmetric tensor $B_{r,H,\xi}\in L^1$ with $\supp B_{r,H,\xi}\subseteq \overline{B_H(0)}$ and a scalar pressure $\pi$ such that
    \begin{equation*}
        \frac{1}{r}D_{r,\xi}+\nabla \pi = 2\pi W_H\xi + \diverg B_{r,H,\xi},\quad \norm{B_{r,H,\xi}}_{L^1}\leq CH,
    \end{equation*}
    where the constant is independent of $r$ and $H$.
\end{lem}
\begin{proof}
    By the identity $D_{r,\xi}=2\pi r\Le(W_r\xi)$, there exists a pressure $\pi$ such that $\frac{1}{r}D_{r,\xi}+\nabla \pi=2\pi W_r\xi$. Thus, it suffices to look for a symmetric tensor satisfying
    \begin{equation*}
        \diverg B_{{r,H,\xi}}=2\pi\left(W_r-W_H\right)\xi.
    \end{equation*}
    As $\xi$ is a constant vector, it suffices to find a vector field $G$ such that
    \begin{equation*}\label{eq:field-G-conditions}
        \diverg G=2\pi\left(W_r-W_H\right),\quad \curl G=0.
    \end{equation*}
    Given such a $G$, we can choose the symmetric tensor as
    \begin{equation*}
        B_{{r,H,\xi}}:=\xi\otimes G+G\otimes\xi-(\xi\cdot G)I_2,\quad\diverg B_{{r,H,\xi}}=\xi\diverg G+\xi^\perp \curl G.
    \end{equation*}
    Note that $W$ is radial; thus, we choose the ansatz $G(x)=g(\abs{x})x$. Independent of $g$, it is curl free, and the divergence equation becomes for $\rho:=\abs{x}>0$.
    \begin{equation*}
        \frac{d}{d\rho}[\rho^2g(\rho)]=2\pi\rho (W_r-W_H)(\rho e_1),
    \end{equation*}
    where we multiplied by $\rho$ and evaluated at $\rho e_1$. Integrating and applying polar coordinates yield
    \begin{align*}
        G(x)&=\frac{x}{\abs{x}^2}\int_{B_{\abs{x}}}(W_r-W_H)(y)\;dy=\frac{2\pi x}{\abs{x}^2}\int_0^{\abs{x}}\rho(W_r-W_H)(\rho e_1)\;d\rho\\&=2\pi x\int_0^1s(W_r-W_H)(s\abs{x} e_1)\;ds=2\pi x\int_0^1s(W_r-W_H)(sx)\;ds\in C^1.
    \end{align*}
    As a direct consequence of the construction, we have $\supp B_{{r,H,\xi}}\subseteq\supp G\subseteq \overline{B_H(0)}$. Finally, by the scale invariance of $W_r$ in $L^1$, we obtain
    \begin{equation*}
        \norm{B_{{r,H,\xi}}}_{L^1}\leq C\left(\norm{W_r}_{L^1}+\norm{W_H}_{L^1}\right)\int_{B_H}\frac{dx}{\abs{x}}\leq CH.
    \end{equation*}
\end{proof}
With Lemma \ref{lem:force-spreading}, we have for some pressure $p_v$,
\begin{equation*}
    \partial_tv+\diverg(v\otimes v)+\nabla p_v=U+\diverg F,
\end{equation*}
where $U:=2\pi r\eta'W_H(\cdot-X)\xi$ and $F:=r\eta'B_{r,H,\xi}(\cdot-X)$ is piecewise continuous into $L^1$.
\subsection{Time correction}\label{subsec:time-correction}
We construct the time correction on short intervals $I_0\subset I$ and then join the resulting perturbations, requiring the amplitude $\eta$ to vanish at the endpoints of each $I_0$. Let $I_0=[t_0,t_0+\tau]$ be further divided into finitely many subintervals. On each subinterval, we fix a direction $\xi\in\mathbb S^1$ and require that the amplitude $\eta$ vanishes at both endpoints. With $X'=\eta\xi/r$ on each subinterval, we can decompose the force
\begin{equation*}
    U=\partial_t(2\pi r\eta W_H(\cdot-X)\xi)+\diverg(2\pi \eta^2W_H(\cdot-X)\xi\otimes\xi).
\end{equation*}
This allows us to express the average of $U$ over $I_0$ as a divergence
\begin{equation*}\label{def:averaged-tensor}
    \overline{U}:=\frac{1}{\tau}\int_{t_0}^{t_0+\tau}U(t)\;dt=\diverg A,\quad \text{with }A:=\frac{2\pi}{\tau}\int_{t_0}^{t_0+\tau}
\eta(t)^2W_H(\cdot-X(t))\,\xi(t)\otimes\xi(t)\;dt.
\end{equation*}
The time correction $z$ now replaces the force $U$ with its average $\overline{U}$:
\begin{equation*}
    z(t):=-\int_{t_0}^t\Le\left(U(s)-\overline{U}\right)\;ds,\quad \diverg z=0,\quad z(t_0)=z(t_0+\tau)=0,
\end{equation*}
with
\begin{equation*}
z\in C(I_0;L^p),\quad
\curl z\in C(I_0;L^1),
\quad 1<p<\infty,
\end{equation*}
and, for some pressure $p_z$,
\begin{equation*}
    \partial_tz+U+\nabla p_z=\overline{U}=\diverg A.
\end{equation*}
Locally on $I_0$, we set
\begin{equation}\label{def:perturbation}
    w:=v+z
\end{equation}
as the whole perturbation, which satisfies
\begin{align*}
    \begin{cases}
            \partial_t w+\diverg(w\otimes w)+\nabla p_w=\diverg(A+F+v\otimes z+z\otimes v+z\otimes z),\\
            \diverg w=0,\quad w(t_0)=w(t_0+\tau)=0,
        \end{cases}
\end{align*}
for some pressure $p_w$. In the following lemma, we collect the relevant sizes for $w$ and $F$.
\begin{lem}\label{lem:perturbation-sizes}
    For $p\in(1,\infty)$, we have
    \begin{align*}
        \norm{w}_{C(I_0;L^p)}&\leq C\left(
r^{2/p-1}\norm{\eta}_{C(I_0)}
+\frac{\tau r}{H^{2-2/p}}\norm{\eta'}_{L^\infty(I_0)}\right),\\
\norm{\curl w}_{C(I_0;L^1)}
&\leq
C\left(
\norm{\eta}_{C(I_0)}
+\frac{\tau r}{H}\norm{\eta'}_{L^\infty(I_0)}
\right),\\
\norm{F}_{L^\infty(I_0;L^1)}&\leq CHr\norm{\eta'}_{L^\infty(I_0)},\\
\norm{z}_{C(I_0;L^2)}&\leq C
\frac{\tau r}{H}\norm{\eta'}_{L^\infty(I_0)}.
    \end{align*}
    where $C$ depends only on the fixed dipole $D$ and $p$.
\end{lem}
\begin{proof}
    By Lemma \ref{lem:force-spreading} and the definitions, we have
    \begin{align*}
        \norm{w}_{C(I_0;L^p)}&\leq \norm{v}_{C(I_0;L^p)}+\norm{z}_{C(I_0;L^p)}\leq \norm{\eta}_{C(I_0)}\norm{D_{r,\xi}}_{L^p}+\int_{I_0}\norm{\Le(U(s)-\overline{U})}_{L^p}\;ds\\
        &\leq r^{2/p-1}\norm{\eta}_{C(I_0)}\norm{D}_{L^p}+2\tau\norm{\Le U}_{L^\infty(I_0;L^p)}\\&=r^{2/p-1}\norm{\eta}_{C(I_0)}\norm{D}_{L^p}+\frac{2\tau r}{H}\norm{\eta'}_{L^\infty(I_0)}\norm{D_{H,\xi}}_{L^p}\\
        &\leq \norm{D}_{L^p}\left(r^{2/p-1}\norm{\eta}_{C(I_0)}+\frac{2\tau r}{H^{2-2/p}}\norm{\eta'}_{L^\infty(I_0)}\right),
    \end{align*}
    similarly, 
    \begin{align*}
        \norm{\curl w}_{C(I_0;L^1)}&\leq \norm{\eta}_{C(I_0)}\norm{\curl D_{r,\xi}}_{L^1}+\frac{2\tau r}{H}\norm{\eta'}_{L^\infty(I_0)}\norm{\curl D_{H,\xi}}_{L^1}\\
        &=\norm{\curl D}_{L^1}\left(\norm{\eta}_{C(I_0)}+\frac{2\tau r}{H}\norm{\eta'}_{L^\infty(I_0)}\right),
    \end{align*}
    and finally
    \begin{align*}
        \norm{F}_{L^\infty(I_0;L^1)}\leq r\norm{\eta'}_{L^\infty(I_0)}\norm{B_{{r,H,\xi}}}_{L^1}\leq CHr\norm{\eta'}_{L^\infty(I_0)}.
    \end{align*}
    The last estimate follows from the estimates above.
\end{proof}
\subsection{Geometric decomposition}\label{subsec:geometric-decomposition}
We want to use the averaged tensor $A$ to contract the Reynolds stress $R$. Each subinterval of $I_0$ contributes to $A$ a scalar multiple of $\xi\otimes\xi$, with a fixed direction $\xi$. At a fixed time, we therefore seek a sum of spatially localized rank-one tensors that approximately cancels the frozen stress $R$ up to a scalar part, which can be absorbed into the pressure. The approximation uses equally weighted squares of a common size, which allows us to pass the dipole in parallel with a fixed radius and a common amplitude profile.
\begin{lem}\label{lem:geometric-decomposition}
    Let $f\in L^1(0,1)$ be nonnegative, $\int_0^1f\;dx=1$, and extended by $0$ outside $(0,1)$. For any symmetric matrix field $S\in L^1$ and $\varepsilon>0$, there exist a scalar $q\in L^1$, $M\geq 0$, $l>0$, $J\in\N$, points $x_1,\dots, x_J\in\R^2$, and directions $\xi_1,\dots, \xi_J\in \mathbb{S}^1$ such that, for the squares $Q_j:=\set{x_j+lk\xi_j +lm\xi^\perp_j:k,m\in(0,1)}$ and the decomposition 
    \begin{equation*}
    A_0(x):=
    \frac{M}{J l^2}
    \sum_{j=1}^J
    f\left(\frac{(x-x_j)\cdot\xi_j}{l}\right)
    \mathbf 1_{Q_j}(x)\,\xi_j\otimes\xi_j,
    \end{equation*}
    we have
    \begin{equation*}
        \norm{S+A_0-qI_2}_{L^1}<\varepsilon,\quad M\leq C\norm{S}_{L^1},
    \end{equation*}
    where $C$ is a generic constant.
\end{lem}
\begin{proof}
    Set $q:=16\abs{S}$. We apply the geometric decomposition in \cite[Section 5]{BC23} to $I_2-\frac{1}{q}S$ on $\set{S\neq0}$, which yields, after multiplication with $q$, four directions $\overline{\xi}_i\in \mathbb S^1$ and nonnegative weights $a_i\in L^1$, continued by $0$ on $\set{S=0}$, such that
    \begin{equation*}
        qI_2-S=\sum_{i=1}^4a_i\overline{\xi}_i\otimes\overline{\xi}_i,\quad a_i\leq Cq.
    \end{equation*}
    Starting from this decomposition, we want to build $A_0$. First, set 
    \begin{equation*}
        M:=\sum_{i=1}^4\norm{a_i}_{L^1}\leq C\norm{S}_{L^1}.
    \end{equation*}
    If $M=0$, choose $A_0=0$. Otherwise, we define, for $\xi\in\mathbb S^1$ and $l>0$, the kernel
    \begin{equation*}
        K_{l,\xi}(x):= \frac{1}{l^2}f\left(\frac{x\cdot\xi}{l}\right)\mathbf{1}_{(0,1)}\left(\frac{x\cdot\xi^\perp}{l}\right)\geq0,\quad\int_{\R^2}K_{l,\xi}\;dx=1,\quad \supp K_{l,\xi}\subseteq \overline{B_{\sqrt{2}l}(0)}.
    \end{equation*}
    By continuity of translations in $L^1$, we can choose $l>0$ such that
    \begin{align*}
        \sum_{i=1}^{4}\norm{a_i*K_{l,\overline{\xi}_i}-a_i}_{L^1}\leq\sum_{i=1}^{4}\sup_{\abs{h}\leq\sqrt{2}l}\norm{a_i(\cdot-h)-a_i}_{L^1}\int_{\R^2}K_{l,\overline{\xi}_i}\;dx<\frac{\varepsilon}{3}.
    \end{align*}
    Thus, by setting
    \begin{equation*}
        A_l:=\sum_{i=1}^4\left(a_i*K_{l,\overline{\xi}_i}\right)\overline{\xi}_i\otimes\overline{\xi}_i,
    \end{equation*}
    we have $\norm{S+A_l-qI_2}_{L^1}<\frac{\epsilon}{3}$. Next, we approximate $A_l$ by a finite sum of translated kernels. Using \cite[Corollary~8, p.~48]{DiestelUhl1977}, we obtain points $y_k\in\R^2$, indices $i_k\in\set{1,2,3,4}$, and coefficients $\alpha_k\geq0$, for $k\in\set{1,\dots,N}$, such that
    \begin{equation*}
        \norm{A_l-\sum_{k=1}^N\alpha_kK_{l,\overline{\xi}_{i_k}}(\cdot-y_k)\overline{\xi}_{i_k}\otimes\overline{\xi}_{i_k}}_{L^1}<\frac{\eps}{3},\quad\sum_{k=1}^N\alpha_k=M.
    \end{equation*}
    To obtain equal coefficients, choose integers $n_k\geq0$ and $J\geq1$ such that
    \begin{equation*}
        \sum_{k=1}^N\abs{\alpha_k-\frac{Mn_k}{J}}<\frac{\eps}{3},\quad \sum_{k=1}^Nn_k=J.
    \end{equation*}
    Our final approximation is then
    \begin{equation*}
        A_0:=\frac{M}{J}\sum_{k=1}^N\sum_{r=1}^{n_k}K_{l,\overline{\xi}_{i_k}}(\cdot-y_k)\overline{\xi}_{i_k}\otimes\overline{\xi}_{i_k},
    \end{equation*}
    which has the form in the statement after relabeling and satisfies
    \begin{align*}
        \norm{S+A_0-qI_2}_{L^1}<\frac{\eps}{3}+\frac{\eps}{3}+\sum_{k=1}^N\abs{\alpha_k-\frac{Mn_k}{J}}\norm{K_{l,\overline{\xi}_{i_k}}(\cdot-y_k)\overline{\xi}_{i_k}\otimes\overline{\xi}_{i_k}}_{L^1}<\eps.
    \end{align*}
\end{proof}
\subsection{Proof of Proposition \ref{prop:iteration-step}}
\begin{proofsection}
    If $\norm{R}_{L^\infty(I;L^1)}=0$, choose $w=\tilde{R}=0$. Otherwise, by piecewise continuity, we can choose a partition into finitely many intervals $K$ and choose times $t_K\in \operatorname{int} K$ such that
    \begin{equation*}
        R\in C(\operatorname{int}K;L^1),\quad \norm{R-R(t_K)}_{L^\infty(K;L^1)}<\frac{1}{16}\norm{R}_{L^\infty(I;L^1)}.
    \end{equation*}
    For $R(t_K)$, we apply Lemma \ref{lem:geometric-decomposition} to obtain a decomposition 
    \begin{equation*}
    A_0(x)=
    \frac{M}{J l^2}
    \sum_{j=1}^J
    f\left(\frac{(x-x_j)\cdot\xi_j}{l}\right)
    \mathbf 1_{Q_j}(x)\,\xi_j\otimes\xi_j,\quad Q_j:=\set{x_j+lk\xi_j +lm\xi^\perp_j:k,m\in(0,1)},
    \end{equation*}
    with profile $f(s)=\frac{8}{\pi}\sqrt{s(1-s)}$, and some scalar $q\in L^1$ such that
    \begin{equation*}
        \norm{R(t_K)+A_0-qI_2}_{L^1}<\frac{1}{16}\norm{R}_{L^\infty(I;L^1)},\quad M\leq C\norm{R}_{L^\infty(I;L^1)}.
    \end{equation*}
    If $M=0$, choose $w=0$ and $\tilde{R}=R-qI_2$, so we may assume $M>0$. As a note, $J$ and $l$ are fixed from now on and the generic constant $C$ in the error estimates below may depend on them. Divide each square $Q_j$ into $N$ strips, parallel to $\xi_j$, and divide the fixed interval $K$ into $N$ time intervals $I_0$ of length $\tau=\abs{K}/N$. To keep matters simple, we choose the same $N$ for the temporal and spatial subdivision.
    
    During $I_0$, we now choose the amplitude $\eta$ and center $X$ of the moving dipole \eqref{def:moving-dipole} such that the averaged tensor
    \begin{equation*}
        A=\frac{2\pi}{\tau}\int_{t_0}^{t_0+\tau}\eta(t)^2W_H(\cdot-X(t))\,\xi(t)\otimes\xi(t)\,dt.
    \end{equation*}
    approximates $A_0$. We first compare it with
    \begin{equation*}
        (A_0*W_H)(x)=\frac{M}{Jl^2}\sum_{j=1}^J\int_0^l\int_0^lf\left(\frac{s}{l}\right)W_H(x-x_j-s\xi_j-h\xi_j^\perp)\xi_j\otimes\xi_j\;ds\;dh,\quad H>0.
    \end{equation*} 
    We pick $A_0*W_H$ as we can compare integrands and $\norm{A_0*W_H-A_0}_{L^1}\to 0$ as $H\to0$. \\
    During a passage through $Q_j$, pick $\xi=\xi_j$. Next, we need to pass through all $N$ strips of the $J$ squares, thus we have $T=\tau/(JN)$ time per strip. On the $k$th strip of $Q_j$, we set, in local time $t\in[0,T]$,
    \begin{equation*}
        X(t)=x_j+\left(k-\frac{1}{2}\right)\frac{l}{N}\xi_j^\perp+s(t)\xi_j,\quad\text{with }s(0)=0,\quad s(T)=l,
    \end{equation*}
    so the center moves along the middle line of the strip in the direction $\xi_j$ with speed $s'$. To match $A$ and $A_0*W_H$ on the passage of a strip, we require
    \begin{equation*}
        \frac{2\pi}{\tau}\eta(t)^2\;dt=\frac{M}{Jl^2}f\left(\frac{s}l\right)\frac{l}{N}\;ds=\frac{M}{JNl}f\left(\frac{s(t)}l\right)s'(t)\;dt.
    \end{equation*}
    Given this matching condition, $A$ is obtained from $A_0*W_H$ by moving each kernel center onto the middle line of its strip, which can be at most half of the strip width $l/(2N)$. The standard estimate for translations then gives
\begin{align*}
    \norm{A-A_0*W_H}_{L^1}
&\leq
\frac{l}{2N}\norm{\nabla W_H}_{L^1}
\frac{M}{Jl^2}\sum_{j=1}^J
\int_{Q_j}
f\left(\frac{(y-x_j)\cdot\xi_j}{l}\right)\;dy\\
&=
\frac{Ml}{2N}\norm{\nabla W_H}_{L^1}
\leq C\frac{M}{NH},
\end{align*}
where we used $\int_0^1f\;dx=1$. \\
We continue by determining $s$. By $X'=\eta\xi_j/r$, we have $\eta(t)=rs'(t)$, which leads to the ordinary differential equation
    \begin{equation*}
        s'(t)=\frac{MT}{2\pi l r^2}f\left(\frac{s(t)}{l}\right),
        \quad s(0)=0,\quad s(T)=l.
    \end{equation*}
    With our choice of the profile $f$, we get
    \begin{equation*}
        s(t)=\frac{l}{2}\left(1-\cos\left(\frac{\pi t}{T}\right)\right),\quad r=\frac{2T}{\pi l}\sqrt{\frac M\pi},
    \end{equation*}
    and accordingly
    \begin{equation*}
        \eta(t)=rs'(t)=\sqrt{\frac M\pi}\sin\left(\frac{\pi t}{T}\right),\quad \eta(0)=\eta(T)=0.
    \end{equation*}
    Since $\eta$ vanishes at the passage endpoints, we can join the local dipoles and define $w$ as in \eqref{def:perturbation}, with the time correction taken over each whole interval $I_0$. Then $w(a)=w(b)=0$, and the corresponding Reynolds stress is
    \begin{align*}
        \tilde{R}:=&R+A-qI_2+F+u\otimes w+ w\otimes u +w\otimes w-v\otimes v\\
        =&R+A-qI_2+F+u\otimes w+ w\otimes u +w\otimes z+z\otimes w-z\otimes z. 
    \end{align*}
    Even if $R\in C(I;L^1)$, the new stress $\tilde{R}$ might only be piecewise continuous, as $F$ and $A-qI_2$ may jump at subdivision points. By construction, $(u+w,\tilde{R})$ is a solution to \eqref{eq:ER} for some suitable pressure. Next, we want to choose the free parameters $N$ and $H$. Using $r\norm{\eta'}_{L^\infty}=\frac{2M}{\pi l}$ and Lemma \ref{lem:perturbation-sizes}, we have on $I_0$ the perturbation size
    \begin{equation*}
        \norm{\curl w}_{C(I_0;L^1)} + \norm{w}_{C(I_0;L^2)}\leq C\left(
\sqrt{M} + \frac{M\tau}{Hl}\right)\leq C\norm{R}_{L^\infty(I;L^1)}^{1/2}+C(l)\frac{M\tau}{H},
    \end{equation*}
    and the error sizes
    \begin{align*}
&\norm{w}_{C(I_0;L^{3/2})}\leq
C\left(r^{1/3}\sqrt{M}+\frac{M\tau}{H^{2/3}}
\right),\quad
\norm{F}_{L^\infty(I_0;L^1)}\leq CMH,\quad
\norm{z}_{C(I_0;L^2)}\leq C\frac{M\tau}{H}.
    \end{align*}
    In total, we obtain for the new Reynolds stress
    \begin{align*}
        \norm{\tilde{R}}_{L^\infty(I_0;L^1)}\leq&\norm{R+A_0-qI_2}_{L^\infty(I_0;L^1)}+\norm{A-A_0*W_H}_{L^\infty(I_0;L^1)}+\norm{A_0*W_H-A_0}_{L^1}\\&+\norm{F}_{L^\infty(I_0;L^1)}+2\norm{u}_{C(I_0;L^3)}\norm{w}_{C(I_0;L^{3/2})}+\\&(2\norm{w}_{C(I_0;L^2)}+\norm{z}_{C(I_0;L^2)})\norm{z}_{C(I_0;L^2)}\\
        \leq&\frac{1}{8}\norm{R}_{L^\infty(I;L^1)}+C\frac{M}{NH}+\norm{A_0*W_H-A_0}_{L^1}+CMH\\&+C\norm{u}_{C(I;L^3)}\left(r^{1/3}\sqrt{M}+\frac{M\tau}{H^{2/3}}
\right)+C\left(
\sqrt{M} + \frac{M\tau}{H}\right)\frac{M\tau}{H}.
    \end{align*}
    A convenient choice is $H=N^{-1/2}$. Recalling that $\tau\leq CN^{-1}$ and $r\leq CN^{-2}$, it ensures that $r<H$, for sufficiently large $N$, and
    \begin{equation*}
        \frac{1}{NH}\to0,\quad\frac{\tau}{H}\to0,\quad\frac{\tau}{H^{2/3}}\to0\quad\text{as }N\to\infty.
    \end{equation*}
    Moreover, $\norm{A_0*W_H-A_0}_{L^1}\to 0$ because $H\to0$. These estimates are uniform over the intervals $I_0$ for a fixed $K$. Finally, as there are only finitely many $K$, we may pick $N$ large enough such that
    \begin{align*}
        \norm{\tilde{R}}_{L^\infty(I;L^1)}&\leq\frac{1}{4}\norm{R}_{L^\infty(I;L^1)},\\
        \norm{\curl w}_{C(I;L^1)} + \norm{w}_{C(I;L^2)}&\leq C\norm{R}_{L^\infty(I;L^1)}^{1/2}.
    \end{align*}
    As a final note, the required regularity follows from Lemma \ref{lem:dipole}.
\end{proofsection}
\section{Proof of Theorem \ref{thm:main}}\label{sec:proof-main-thm}
\begin{proofsection}
    Let $(\overline{u},\overline{R})$ be a solution to \eqref{eq:ER} from Proposition \ref{prop:ExSubsol}. For $j\in\Z$, we set the time intervals $J_j:=[2^j,2^{j+1}]$. We iterate Proposition \ref{prop:iteration-step} on each $J_j$ and concatenate to obtain a sequence of perturbations $w_q$ and Reynolds stresses $R_q$ such that for all $j\in\Z$:
    \begin{align*}
        &\norm{R_q}_{L^\infty(J_j;L^1)}\leq C 4^{-q}\norm{\overline{R}}_{L^\infty(J_j;L^1)},\\
        &\norm{w_q}_{C(J_j,L^2)}+\norm{\curl w_q}_{C(J_j,L^1)}\leq C 2^{-q}\norm{\overline{R}}_{L^\infty(J_j;L^1)}^{1/2},\\
        &R_q(0)=0,\quad w_q(0)=w_q(2^j)=0.
    \end{align*}
    Therefore, $\sum_{k=1}^qw_k$ is a Cauchy sequence in $C([0,\infty);L^2)$ and $R_q\to0$ in $L^\infty([0,\infty);L^1)$. Hence, there is a $w\in C([0,\infty);L^2)$ such that $\sum_{k=1}^qw_k\to w$ in $C([0,\infty);L^2)$ and, after relabeling a subsequence, $w$ satisfies 
    \begin{equation*}
        \curl w \in C([0,\infty);L^1),\quad w(0)=0,\quad \curl w(0)=0.
    \end{equation*}
    Furthermore, $u:=\overline{u}+w$ is a solution to \eqref{eq:E} with $u(2^j)=\overline{u}(2^j)$ for all $j\in\Z$. Due to Proposition \ref{prop:ExSubsol}, we have
    \begin{align*}
        u-u_0=(\overline{u}-u_0)+w\in C([0,\infty);L^2),\quad
        \omega:=\curl u=\curl \overline{u}+\curl w\in C((0,\infty);L^1).
    \end{align*}
    Furthermore, if $\omega_0\in L^1$, we have with Proposition \ref{prop:ExSubsol} that $\omega\in C([0,\infty);L^1)$. Otherwise, we get with \eqref{eq:LinftyL1},
    \begin{equation*}
        \limsup_{t\to0}\norm{\omega(t)}_{\mathcal M}\leq C+\lim_{t\to0}\norm{\curl w(t)}_{L^1}=C,
    \end{equation*}
    which combined with $\omega(t)\to\omega_0$ in distributions, yields $\omega\in C_{w*}([0,\infty);\mathcal{M})$, by density.\\
    Lastly, we show nonuniqueness by varying the initial subsolution at a preserved time, say $t=1$. Let $B_1$ be the tensor from Lemma \ref{lem:phiProperties} and pick a test function $\chi\in C^\infty_c((1/2,2))$ with $\chi(1)=1$. For $n\in\N$, we define
    \begin{equation*}
        \overline{u}_n:=\overline{u}+n\chi\diverg B_1,\quad \overline{R}_n:=\overline{R}+n\chi'B_1+\overline{u}_n\otimes \overline{u}_n-\overline{u}\otimes\overline{u}.
    \end{equation*}
    By construction, $(\overline{u}_n,\overline{R}_n)$ is a solution to \eqref{eq:ER}, $\overline{u}_n(t)=\overline{u}(t)$ for $t<1/2$, and $(\overline{u}_n,\overline{R}_n)$ has the features of Proposition \ref{prop:ExSubsol}. Repeating the convex integration scheme for each $n\in\N$ gives solutions $u_n$ to \eqref{eq:E} satisfying
    \begin{equation*}
        u_n(1)=\overline{u}(1)+n\diverg B_1.
    \end{equation*}
    Note that $u_n-u_m=(u_n-u_0)-(u_m-u_0)\in C([0,\infty);L^2)$. Thus, we have pairwise distinct solutions, as they differ at $t=1$,
    \begin{equation*}
        u_m(1)-u_n(1)=(m-n)\diverg B_1\neq 0,\quad \left(\curl\diverg B_1=\varphi_1-\varphi_{1/2}\neq0\right),
    \end{equation*}
    which concludes the proof.
\end{proofsection}
\appendix
\section{Classical results in Yudovich theory}
We recall two classical lemmas about the two-dimensional vorticity formulation of Euler. The proofs, up to small adaptations, can be found in the literature. The first one collects some standard properties of the Biot--Savart kernel. We state it for a general measure $\mu\in\mathcal M\cap H^{-1}(\mathbb R^2)$ because we apply it to different vorticities.

\begin{lem}\label{lem:FourProp}
    If $\mu \in \mathcal{M} \cap H^{-1}$ and $v = K \ast \mu$, then $v \in L^2_{\mathrm{loc}}$, with $\diverg v = 0$ and $\curl v = \mu$ in the sense of distributions. If $v \in L^2$ with $\diverg v = 0$ and $\mu = \curl v \in \mathcal{M}$, then $v = K \ast \mu$ and $\mu(\R^2) = 0$.
\end{lem}
\begin{proof}
    Applying \cite[Theorem 2.1]{CieslakEtAl2019} to the positive and negative parts of $\mu$, we obtain $v \in L^1_{\mathrm{loc}}$ and the distributional identities. Since $\mu \in H^{-1}$, we have $\Delta v = \nabla^\perp \mu$ in $H^{-2}$. By elliptic regularity (see \cite[Corollary~4.45]{Folland1983}), we conclude that $v \in L^2_{\mathrm{loc}}$. The last statement follows from the Fourier argument in \cite[Lemma 2.4]{Gallay2012}. The result is stated there for $\mu \in L^1$, but the same proof applies to $\mu \in \mathcal{M}$, since the Fourier transform of a finite measure is also continuous.
\end{proof}

The second lemma is Yudovich's theorem, which ensures global well-posedness and conservation of the $L^p$ norms for bounded vorticity \cite{Yudovich1963}.

\begin{lem}\label{lem:Yudov}
    Let $\omega_0 \in L^1 \cap L^\infty$ and $u_0 = K \ast \omega_0$. Then there exists a unique solution $u$ of \eqref{eq:E} with initial data $u_0$ in the class $u = K \ast \omega$, where $\omega := \curl u \in L^\infty_{\mathrm{loc}}([0,\infty); L^1 \cap L^\infty)$. The flow $X \colon [0,\infty) \times \R^2 \to \R^2$ generated by $u$ is measure preserving, and for all $t\geq 0$,
    \begin{align}\label{eq:Yud}
        \omega(t) = \omega_0 \circ X(t)^{-1},
        \qquad
        \|\omega(t)\|_{L^p} = \|\omega_0\|_{L^p}
        \quad 1 \le p \le \infty.
    \end{align}
    The following continuity properties hold:
    \begin{align}\label{eq:cont}
        \omega \in C([0,\infty);L^1), \qquad u \in C([0,\infty);L^\infty\cap L^3).
    \end{align}
    Moreover, there exists a constant $C>0$ such that
    \begin{align}\label{eq:velocityandpressure}
        \sup_{t\geq 0}\|u(t)\|_{L^\infty}
        \leq C\|\omega_0\|_{\mathcal{M}}^{1/2}\|\omega_0\|_{L^\infty}^{1/2}.
    \end{align}
    Finally, for $q \in \{3/2,2\}$, there exists $C=C(\|\omega_0\|_{\mathcal{M}})$ such that, for all $s,t\geq 0$,
    \begin{align}\label{eq:Lipcont}
        \|u(t)-u(s)\|_{L^q} \leq C|t-s|(1+\|\omega_0\|_{L^\infty}).
    \end{align}
\end{lem}
\begin{proof}
   The first part of the lemma is proved in \cite[Theorem 1]{BernicotKeraani}, which extends the work of Yudovich \cite{Yudovich1963}. In particular, uniqueness is proved in \cite[Theorem 1]{BernicotKeraani}. The existence of the flow map $X$ and the identities in \eqref{eq:Yud} can be found in \cite[Section 4.2]{BernicotKeraani}, and the continuity properties in \eqref{eq:cont} are proved in \cite[Remark 1]{BernicotKeraani}.

   To check \eqref{eq:velocityandpressure}, notice that, by the Sobolev embedding, the Calderón--Zygmund estimates, and interpolation, we have
   \begin{align*}
       \|u(t)\|_{L^4}
       &\lesssim \|\nabla u(t)\|_{L^{4/3}}
       \lesssim \|\omega(t)\|_{L^{4/3}}
       \leq \|\omega(t)\|_{L^1}^{3/4}\|\omega(t)\|_{L^\infty}^{1/4}
       = \|\omega_0\|_{L^1}^{3/4}\|\omega_0\|_{L^\infty}^{1/4}.
   \end{align*}
   Since $\omega_0 \in L^1$, we have $\|\omega_0\|_{L^1}=\|\omega_0\|_{\mathcal{M}}$, and so
   \begin{align*}
       \|u(t)\|_{L^4}
       &\lesssim \|\omega_0\|_{\mathcal{M}}^{3/4}\|\omega_0\|_{L^\infty}^{1/4}.
   \end{align*}
   In the same way, one can show that $\|\nabla u(t)\|_{L^4}\lesssim \|\omega_0\|_{\mathcal{M}}^{1/4}\|\omega_0\|_{L^\infty}^{3/4}$.
   Then, by the Gagliardo--Nirenberg inequality,
   \begin{align*}
       \|u(t)\|_{L^\infty}
       \lesssim \|u(t)\|_{L^4}^{1/2}\|\nabla u(t)\|_{L^4}^{1/2}
       \lesssim \|\omega_0\|_{\mathcal{M}}^{1/2}\|\omega_0\|_{L^\infty}^{1/2}.
   \end{align*}
   For the last part of the lemma, fix $0\leq s\leq t$ and notice that, in distributions,
   \begin{align*}
       u(t)-u(s)
       = \int_s^t \partial_\tau u(\tau) \dd \tau
       = K \ast \int_s^t \partial_\tau \omega(\tau) \dd \tau
       = -K \ast \diverg \int_s^t u(\tau)\,\omega(\tau) \dd \tau.
   \end{align*}
   The operator $K \ast \diverg$ is bounded from $L^q$ to $L^q$ with norm at most $C_q$ for $q \in (1,\infty)$. Then
   \begin{align*}
       \|u(t)-u(s)\|_{L^q}
       &\leq C_q \int_s^t \|u(\tau)\|_{L^\infty(\R^2)} \|\omega(\tau)\|_{L^q} \dd \tau
       \leq C_q |t-s|\,\|u\|_{L^\infty([s,t] \times \R^2)} \|\omega_0\|_{L^q}.
   \end{align*}
   Using \eqref{eq:velocityandpressure} and interpolation in $L^q$, we obtain
   \begin{align*}
       \|u(t)-u(s)\|_{L^q}
       &\lesssim |t-s|\,\|\omega_0\|_{\mathcal{M}}^{1/2}
       \|\omega_0\|_{L^\infty}^{1/2}
       \|\omega_0\|_{\mathcal{M}}^{1/q}\|\omega_0\|_{L^\infty}^{1-1/q}
       \lesssim |t-s|\,\|\omega_0\|_{L^\infty}^{1/2}\|\omega_0\|_{L^\infty}^{1-1/q},
   \end{align*}
   where we have omitted the dependence on $\|\omega_0\|_{\mathcal{M}}$. Since $0<3/2-1/q\leq1$ for $q\in\{3/2,2\}$, we obtain \eqref{eq:Lipcont}.
\end{proof}

\bibliographystyle{alpha}
\bibliography{references}
\end{document}

%% file: dipole_crossings.tikz
% Editable TikZ body. No raster image or external drawing is embedded.
% Preamble: \usepackage{tikz}
%           \usetikzlibrary{decorations.pathreplacing}
% All visible subdivisions are schematic; the labels denote the general scheme.
\begingroup%
% Monochrome styles, shared by the standalone and manuscript versions.
\definecolor{FigureInk}{gray}{0}%
\definecolor{StripRule}{gray}{0.67}%
\definecolor{EnlargementRule}{gray}{0.72}%
\definecolor{CoreFill}{gray}{0.85}%
% An original diagram of the present construction.
% The time-axis composition is informed by BCK26, Figure 1.
\begin{tikzpicture}[x=1cm,y=1cm,
  font=\fontsize{9}{11}\selectfont,
  text=FigureInk,line cap=round,line join=round,
  track/.style={draw=FigureInk,line width=.55pt},
  reset/.style={draw=FigureInk,line width=.45pt,
    dash pattern=on 2.4pt off 2pt,->,>=latex},
  endpoint/.style={draw=FigureInk,fill=white,line width=.4pt},
  brace/.style={draw=FigureInk,line width=.45pt,
    decorate,decoration={brace,mirror,amplitude=4pt}}]

  \path[use as bounding box] (-.30,-1.50) rectangle (15.00,7.15);

  % The central time block is enlarged into the spatial diagram above it.
  % These unarrowed light lines are enlargement guides, not center paths.
  \draw[EnlargementRule,line width=.35pt] (5.30,.16) -- (4.70,1.75);
  \draw[EnlargementRule,line width=.35pt] (8.90,.16) -- (9.50,1.75);

  % Q_j and four illustrative strips. The number of drawn lines is schematic.
  \draw[FigureInk,line width=.7pt] (4.70,1.75) rectangle (9.50,6.55);
  \foreach \y in {2.95,4.15,5.35} {
    \draw[StripRule,line width=.3pt] (4.70,\y) -- (9.50,\y);
  }
  \node[anchor=south] at (7.10,6.65) {$Q_j$};

  % Jumps from the exit of one strip to the next entry point.
  % These are instantaneous resets while eta=0, not connecting trajectories.
  \draw[reset] (9.50,2.35) -- (4.74,3.54);
  \draw[reset] (9.50,3.55) -- (4.74,4.74);
  \draw[reset] (9.50,4.75) -- (4.74,5.94);

  % Every active crossing has the same direction xi_j.
  \foreach \y in {2.35,3.55,4.75,5.95} {
    \draw[track] (4.70,\y) -- (9.50,\y);
    \draw[track,->,>=latex] (8.43,\y) -- (8.93,\y);
    \path[endpoint] (4.70,\y) circle (.042);
    \path[endpoint] (9.50,\y) circle (.042);
  }
  \node[fill=white,inner xsep=2.3pt,inner ysep=1.5pt]
    at (8.05,2.71) {$\eta=0$};

  % One active vorticity core (not a compactly supported velocity field).
  \begin{scope}[shift={(6.43,3.55)}]
    \path[fill=white,draw=FigureInk,line width=.6pt] (0,0) circle (.27);
    \path[fill=CoreFill,draw=FigureInk,line width=.25pt]
      (0,.125) ellipse (.19 and .105);
    \path[fill=white,draw=FigureInk,line width=.25pt]
      (0,-.125) ellipse (.19 and .105);
    \node[font=\fontsize{7}{8}\selectfont,inner sep=0pt] at (0,.125) {$+$};
    \node[font=\fontsize{7}{8}\selectfont,inner sep=0pt] at (0,-.125) {$-$};
    \draw[FigureInk,line width=.35pt] (0,0) -- (.27,0);
    \fill[FigureInk] (0,0) circle (.018);
    \node[anchor=west,fill=white,inner sep=.8pt] at (.31,.09) {$r$};
    \draw[FigureInk,line width=.35pt] (0,0) -- (-.46,.40);
    \node[anchor=east,fill=white,inner sep=1pt] at (-.47,.41) {$X$};
    \draw[FigureInk,line width=.35pt] (.19,-.19) -- (.55,-.34);
    \node[anchor=west,fill=white,inner sep=1pt] at (.62,-.38) {$v$};
  \end{scope}

  % Direction; no spatial scale not introduced in the subsection is labelled.
  \draw[track,->,>=latex] (10.02,2.10) -- (10.94,2.10);
  \node[anchor=west] at (11.03,2.10) {$\xi_j$};
  % The fixed square size is suppressed in the proportional strip-width label.
  \draw[FigureInk,line width=.35pt,<->,>=latex] (9.91,5.35) -- (9.91,6.55);
  \draw[StripRule,line width=.3pt] (9.67,5.35) -- (10.08,5.35);
  \draw[StripRule,line width=.3pt] (9.67,6.55) -- (10.08,6.55);
  \node[anchor=west] at (10.12,5.95) {$\sim 1/N$};

  % One averaging interval. Visible square blocks have equal durations.
  \foreach \xa/\xb in {.30/3.90,5.30/8.90,10.30/13.90} {
    \draw[FigureInk,line width=.55pt] (\xa,0) -- (\xb,0);
    \foreach \k in {1,2,3} {
      \pgfmathsetmacro{\xx}{\xa+(\xb-\xa)*\k/4}
      \draw[FigureInk,line width=.35pt] (\xx,-.09) -- (\xx,.09);
    }
    \draw[FigureInk,line width=.55pt] (\xa,-.15) -- (\xa,.15);
    \draw[FigureInk,line width=.55pt] (\xb,-.15) -- (\xb,.15);
  }
  \node at (4.60,0) {$\cdots$};
  \node at (9.60,0) {$\cdots$};
  \node[anchor=south] at (7.10,.28) {$Q_j$};

  % All N crossings of Q_j are in its block; all square blocks lie in one average.
  \draw[brace] (5.30,-.24) -- (8.90,-.24);
  \node[anchor=north] at (7.10,-.45) {$N$ crossings};
  \draw[brace] (.30,-.78) -- (13.90,-.78);
  \node[anchor=north] at (7.10,-.99) {one averaging interval: all squares};
\end{tikzpicture}%
\endgroup%